\documentclass[11pt,a4paper]{article}
\usepackage[T1]{fontenc}
\usepackage{amsmath,amsthm}
\usepackage{newtxtext,newtxmath,mathrsfs,anyfontsize,microtype}
\usepackage[margin=29mm,top=28mm,headheight=15pt]{geometry}
\usepackage{fancyhdr,xcolor,tikz}
\definecolor{linkink}{HTML}{145664}
\usepackage[unicode,colorlinks=true,allcolors=linkink]{hyperref}
\hypersetup{pdftitle={A Green potential flow for harmonic maps and geodesic bubble trees},pdfauthor={Zhe Zhang}}

\numberwithin{equation}{section}
\newtheorem{theorem}{Theorem}[section]
\newtheorem{proposition}[theorem]{Proposition}
\newtheorem{lemma}[theorem]{Lemma}
\theoremstyle{definition}
\newtheorem{definition}[theorem]{Definition}

\newcommand{\D}{\mathscr D}
\newcommand{\R}{\mathbb R}
\newcommand{\sph}{\mathbb S^2}
\newcommand{\dd}{\,d}
\newcommand{\vol}{\,dA_h}
\newcommand{\loc}{\mathrm{loc}}
\newcommand{\ang}[1]{\langle #1\rangle}
\DeclareMathOperator{\osc}{osc}
\DeclareMathOperator{\tr}{tr}
\DeclareMathOperator{\dist}{dist}

\begin{document}
\begin{center}
{\LARGE\bfseries A Green potential flow for harmonic maps\\[3pt]
and geodesic bubble trees\par}
\vspace{10pt}
{\large Zhe Zhang\par}
\vspace{4pt}
{\small School of Arts and Sciences, North China Institute of Aerospace Engineering\\[2pt]
\href{mailto:zhangzhe@nciae.edu.cn}{\texttt{zhangzhe@nciae.edu.cn}}\par}
\end{center}
\begin{abstract}
We modify the harmonic map heat flow on closed surfaces to prevent
finite-time bubbling while preserving the conformal class of the
domain. At each time we reconstruct the metric from the energy
distribution of the map using Green potentials. Local dilations
of the domain generate an additional transport term. With cutoffs
chosen in terms of an initial energy bound, we prove global existence
and uniqueness for $H^3$ initial maps and all positive coupling
constants. Every sequence of times tending to infinity has
a subsequence along which the maps converge to a finite bubble tree
and satisfy the energy identity. Outside a single set of times of
finite logarithmic measure, we also obtain subsequential convergence
to a geodesic bubble tree and an asymptotic formula for the lengths
of the connecting curves. For a suitable target we exhibit an open
set of initial maps from the sphere for which the ordinary flow
becomes singular in finite time. For the same data, every limiting
tree of the modified flow has exactly two nonconstant components.
The largest neck diameter between them has a sharp lower bound
of $\pi/2$ in the limit.
\end{abstract}

\section{Introduction}

Let $(\Sigma,h)$ be a closed connected oriented surface and $(N,g_N)$
a closed Riemannian manifold. For maps $f:\Sigma\to N$, the Dirichlet
energy is independent of the choice of metric in the conformal class
of $h$, whereas its $L^2$ gradient is not. Indeed, for any smooth
positive function $w$ on $\Sigma$,
\[
 E_{wh}(f)=E_h(f),\qquad \tau_{wh}(f)=w^{-1}\tau_h(f),
\]
where $\tau_h$ denotes the tension field. Energy concentration can
cause the harmonic map heat flow to become singular in finite time
\cite{CDY,Struwe}. The second identity suggests enlarging the metric
where energy concentrates, so as to slow the flow there without
changing its stationary maps.

Park \cite{Park} introduced a flow in which the conformal factor
evolves together with the map. In \cite{base} we instead recovered
the conformal factor at each instant from the energy distribution
of the current map. The construction was motivated by the choice
of centers and scales in the bubble tree analysis of Parker and
Wolfson \cite{PW} and Parker \cite{Parker}. In a compactness argument
one can pass to a subsequence before choosing how to recenter and
rescale the maps. To define a flow, one must make this choice from
a single map. We therefore used the moments of the energy on
disks of varying centers and radii to assign a weight to each disk
in the construction of a Green potential.

The difficulty is that slowing the flow near a concentration point
also weakens the estimate for the tension field there. For
$\partial_t f=w^{-1}\tau_h(f)$, the energy law controls the
space-time integral of $w^{-1}|\tau_h(f)|^2$, which gives little
information about $\tau_h(f)$ where $w$ is large. For sufficiently
large coupling we proved global existence in \cite{base} and
recovered harmonic components at infinite time. In a radial example
\cite{radial} these components account for all the limiting energy.
In general, however, the decomposition in \cite[Theorem~5.4]{base}
leaves open whether some energy remains in the necks, the
annuli between successive scales.

In this paper we obtain the energy identity without any symmetry
assumption by allowing an additional family of variations of the map.
A conformal change of metric scales the radial and angular
derivatives by the same factor. By contrast, the first variation
of energy under a dilation cut off on a flat annulus measures a
weighted difference of the radial and angular energies. We center
these dilations at the barycenters of the localized energy measures
and weight each by the corresponding first variation, with the sign
chosen to decrease energy. The resulting vector field $X_f$ enters the
equation as a transport term:
\begin{equation}\label{flow}
 \partial_t f=w_f^{-1}\tau_h(f)+df(X_f),\qquad f(0)=f_0 .
\end{equation}
In \cite{base} we exponentiated a sum of Green potentials.
Here we form $w_f h$ by adding the individual metrics, each with
a logarithmic correction. Section~\ref{sec:model}
defines $w_f$ and $X_f$, with coupling constants $\kappa$ and $\xi$,
respectively, and shows that \eqref{flow} is a gradient flow of
$E=E_h$ with the same stationary maps as the ordinary heat flow.

\begin{theorem}[Global existence]\label{main}
Given $E_0>0$, choose the cutoffs as in Section~\ref{sec:model}.
For all $\kappa,\xi>0$ and every $f_0\in H^3(\Sigma,N)$ with
$E(f_0)\le E_0$, equation \eqref{flow} has a unique global strong
solution. It is smooth for $t>0$ and belongs to
$C([0,T];H^3)\cap L^2(0,T;H^4)\cap H^1(0,T;H^2)$ for every $T<\infty$.
\end{theorem}

Our proof of global existence in \cite{base} required a sufficiently
large coupling constant. Here a nonconstant harmonic profile at scale
$r$ about $p$ determines a family of energy packets whose total weight
is bounded below independently of $r$. Their centers lie within $O(r)$
of $p$ and their radii are comparable to $r$. The factor $4\pi$ in
the exponential in Section~\ref{sec:model} makes each corresponding
kernel comparable to $r^{-2}$ on $B_r(p)$. Summing gives
$w_f\ge c\kappa r^{-2}$ on this disk. Thus $\kappa$ affects the
constant in the estimate but not the exponent of $r$.

For a solution as in Theorem~\ref{main} write
$E_\infty=\lim_{t\to\infty}E(f(t))$.
The times in our second result may be prescribed in advance,
without any smallness condition on the tension field.

\begin{theorem}[Bubble trees and energy identity]\label{thm:energy}
Every sequence $t_j\to\infty$ has a subsequence along which $f(t_j)$
converges to a finite bubble tree with harmonic base map
$Q_*:(\Sigma,h)\to N$. Its other components are nonconstant harmonic
spheres $Q_\alpha$, indexed by $V_{\rm en}$, and constant spheres at
branch points. In each component chart the convergence is locally
uniform and strong in $H^1_{\loc}$ away from the attachment points of
the children. Each nonconstant sphere can be recovered by
recentering and rescaling at one of the energy packets used to
define the flow. The energy on each neck tends to zero in
the iterated limit of Section~\ref{tree}, and
\begin{equation}\label{identity}
 E_\infty=E(Q_*)+\sum_{\alpha\in V_{\rm en}} E(Q_\alpha).
\end{equation}
\end{theorem}

The identity \eqref{identity} accounts for the energy of the maps
but does not tell us how the images of two adjacent components are
joined in $N$. This question also arises for the Teichm\"uller harmonic
map flow of Rupflin and Topping \cite{RT}, where the conformal
structure of the domain evolves. Here the conformal class is fixed:
the long cylinders are annuli between different scales of
concentration on the same surface. Each edge of the tree marks a
point on each of the two adjacent components. We call the images of
these points the attaching values. To describe the map on the
neck between them we draw on the analysis of degenerating collars
in \cite{HRT,Rup}.

\begin{theorem}[Geodesic necks]\label{thm:geo}
There is a measurable set $\mathcal B\subset[1,\infty)$ with
$\int_{\mathcal B}dt/t<\infty$ such that for every sequence
$t_j\to\infty$ outside $\mathcal B$, the subsequence in
Theorem~\ref{thm:energy} may be chosen to give the following
conclusions on all edges simultaneously.

Write a neck as a cylinder of length $n_j$ and circumference $2\pi$
in logarithmic coordinates. Let $\mathcal E_j$ be its energy after
removing a strip of width $K\log n_j$ from each end, for $K$
sufficiently large and fixed. The connecting curve obtained from
the projected circle average in Proposition~\ref{prop:length} has
length
\[
 \ell_j=\sqrt{n_j\mathcal E_j/\pi}+o(1),\qquad
 \ell_j\longrightarrow\ell\in[0,\infty].
\]
If $\ell<\infty$, the maps on the trimmed cylinders, rescaled
linearly to $[0,1]\times S^1$, converge uniformly and strongly in
$H^1$ to a constant speed geodesic of length $\ell$ joining the
attaching values, including the constant map when $\ell=0$.
If $\ell=\infty$, the connecting curves, parametrized by arclength
from either end, converge locally to unit speed geodesics on
$[0,\infty)$ starting at the respective attaching values.

When $\ell>0$, the total absolute geodesic curvature of the connecting
curves tends to zero. For $0<\ell<\infty$ their arclength
parametrizations converge strongly in $W^{2,2}$ to the same geodesic
at unit speed, after affine identification of the intervals.
For $\ell=\infty$ the convergence from either end is strong in
$W^{2,2}$ on compact intervals.
\end{theorem}

To explain the restriction on time, let $\lambda(t)$ be the least
radius of a disk whose localized energy $M_t(p,q)$ reaches a fixed
small mass $m_{\rm c}$, taking $\lambda(t)=r_*$ if no such disk
occurs below the cutoff radius $r_*$. Thus, in the notation of
Sections~\ref{sec:model} and~\ref{sec:records},
\begin{equation}\label{def:depth}
 \lambda(t)=\inf\big(\{r_*\}\cup
 \{0<q<r_*:\max_p M_t(p,q)\ge m_{\rm c}\}\big),\qquad
 L(t)=1+\log\frac{r_*}{\lambda(t)} .
\end{equation}
The length of every neck cylinder is at most $L(t_j)+O(1)$.
Writing $\D(t)=-\frac{d}{dt}E(f(t))$, we prove the conclusions of
Theorem~\ref{thm:geo} after passage to a subsequence whenever
$L(t_j)^2\D(t_j)\to0$. Since $L(t)=o(\sqrt t)$
(Proposition~\ref{prop:depth}) and $\D$ is integrable, we can choose
a single exceptional set $\mathcal B$ of finite logarithmic measure
so that this condition holds along every sequence tending to infinity
outside $\mathcal B$ (Section~\ref{stress}).
At these times the weighted tension estimate controls the angular
energy and the dilation term controls the difference between radial
and angular energy. Together they give \eqref{identity}. The
logarithmic correction to the metric gives the additional control
of the covariant acceleration needed in Section~\ref{sec:geodesic}.

For arbitrary sequences the argument is different. In each rescaled
chart we find nearby times at which the unweighted tension is small
away from the concentration points. Local energy estimates then
give convergence to a harmonic map at the prescribed times
(Section~\ref{tree}). To prove \eqref{identity} we approximate the
sum of the component energies by continuous functions of the evolving
map, with an error uniform over all limiting trees.
If this sum were different along two sequences, every intermediate
value would occur as well. This is impossible because the possible
sums form a closed set of measure zero (Section~\ref{sec:all}).

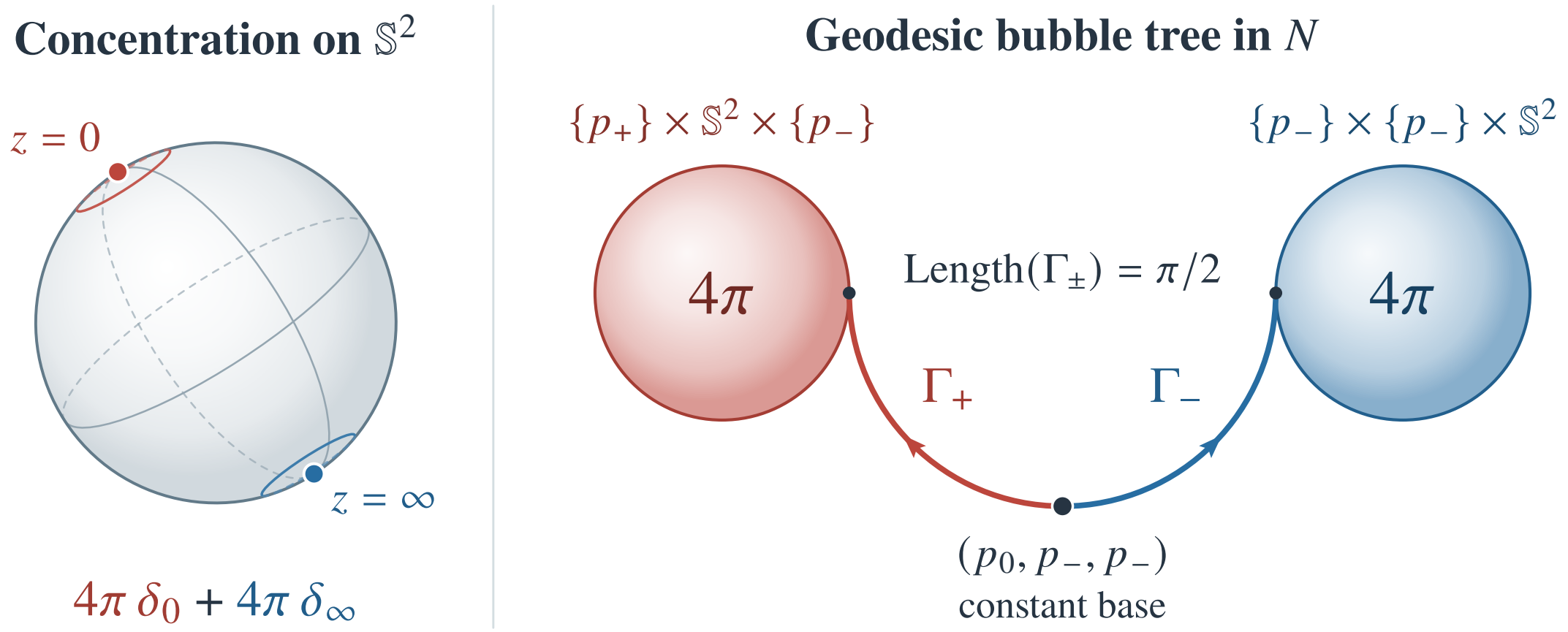
\begin{figure}[ht]
\centering
\definecolor{PWred}{HTML}{BC463C}
\definecolor{PWblue}{HTML}{276DA2}
\definecolor{PWink}{HTML}{263442}
\definecolor{PWslate}{HTML}{678090}
\definecolor{PWline}{HTML}{D4DDE1}
\pgfdeclareradialshading{PWdomain}{\pgfpoint{-7bp}{8bp}}{
  color(0bp)=(white); color(10bp)=(PWslate!5);
  color(20bp)=(PWslate!16); color(25bp)=(PWslate!30);
  color(50bp)=(PWslate!30)}
\pgfdeclareradialshading{PWredsphere}{\pgfpoint{-7bp}{8bp}}{
  color(0bp)=(PWred!4); color(10bp)=(PWred!14);
  color(20bp)=(PWred!34); color(25bp)=(PWred!55);
  color(50bp)=(PWred!55)}
\pgfdeclareradialshading{PWbluesphere}{\pgfpoint{-7bp}{8bp}}{
  color(0bp)=(PWblue!4); color(10bp)=(PWblue!14);
  color(20bp)=(PWblue!34); color(25bp)=(PWblue!55);
  color(50bp)=(PWblue!55)}
\begin{tikzpicture}[
    x=1cm,y=1cm,line join=round,line cap=round,
    font=\fontsize{11}{13}\selectfont,text=PWink,
    title/.style={font=\fontsize{12}{14}\selectfont\bfseries},
    value/.style={font=\fontsize{13}{15}\selectfont},
    gridline/.style={line width=.48pt,draw=PWslate!70},
    back/.style={dash pattern=on 1.7pt off 1.8pt,opacity=.68},
    neck/.style={line width=1.45pt}]
  \path[use as bounding box] (0,0) rectangle (15,5.88);
  \draw[PWline,line width=.55pt] (4.85,.15)--(4.85,5.78);
  \node[title] at (2.34,5.52) {Concentration on $\mathbb S^2$};
  \node[title] at (10,5.52) {Geodesic bubble tree in $N$};

  \begin{scope}[shift={(2.34,2.91)}]
    \shade[shading=PWdomain] (0,0) circle (1.63);
    \begin{scope}[rotate=33]
      \draw[gridline,back] (-1.63,0) arc (180:0:1.63 and .40);
      \draw[gridline] (-1.63,0) arc (180:360:1.63 and .40);
      \draw[gridline,back] (0,1.63) arc (90:270:.61 and 1.63);
      \draw[gridline] (0,1.63) arc (90:-90:.61 and 1.63);
      \draw[PWslate!95!black,line width=.74pt] (0,0) circle (1.63);
      \foreach \sgn/\col in {1/PWred,-1/PWblue}{
        \begin{scope}[yscale=\sgn]
          \draw[\col!80,back,line width=.65pt]
            (-.50,1.535) arc (180:0:.50 and .076);
          \draw[\col!90,line width=.65pt]
            (-.50,1.535) arc (180:360:.50 and .076);
          \filldraw[draw=white,fill=\col,line width=.75pt]
            (0,1.63) circle (.092);
        \end{scope}
      }
    \end{scope}
    \node[PWred!85!black,anchor=south east] at (-.91,1.39) {$z=0$};
    \node[PWblue!85!black,anchor=north west] at (.90,-1.39) {$z=\infty$};
  \end{scope}
  \node[value] at (2.34,.38)
    {$\textcolor{PWred!85!black}{4\pi\,\delta_0}+
       \textcolor{PWblue!85!black}{4\pi\,\delta_\infty}$};

  \begin{scope}[shift={(10,3.18)}]
    \foreach \cx/\col/\tone in {-3.08/PWred/PWredsphere,3.08/PWblue/PWbluesphere}{
      \shade[shading=\tone] (\cx,0) circle (1.15);
      \draw[\col!87!black,line width=.78pt] (\cx,0) circle (1.15);
      \node[font=\fontsize{16}{18}\selectfont,\col!60!black] at (\cx,0) {$4\pi$};
    }
    \node[PWred!70!black] at (-3.08,1.56)
      {$\{p_+\}\times\mathbb S^2\times\{p_-\}$};
    \node[PWblue!70!black] at (3.08,1.56)
      {$\{p_-\}\times\{p_-\}\times\mathbb S^2$};
    \draw[neck,PWred] (0,-1.93) arc (-90:-180:1.93);
    \draw[neck,PWblue] (0,-1.93) arc (-90:0:1.93);
    \foreach \angl/\rot/\col in {-135/-225/PWred,-45/45/PWblue}{
      \begin{scope}[shift={(\angl:1.93)},rotate=\rot]
        \fill[\col] (.11,0)--(-.105,.078)--(-.065,0)--(-.105,-.078)--cycle;
      \end{scope}
    }
    \node at (0,.19) {$\operatorname{Length}(\Gamma_\pm)=\pi/2$};
    \node[value,PWred!85!black] at (-1.03,-.87) {$\Gamma_+$};
    \node[value,PWblue!85!black] at (1.03,-.87) {$\Gamma_-$};
    \fill[PWink] (-1.93,0) circle (.058) (1.93,0) circle (.058);
    \filldraw[fill=PWink,draw=white,line width=.65pt] (0,-1.93) circle (.093);
    \node at (0,-2.38) {$(p_0,p_-,p_-)$};
    \node[font=\fontsize{10}{12}\selectfont] at (0,-2.82) {constant base};
  \end{scope}
\end{tikzpicture}
\caption{The symmetric example of Proposition~\ref{prop:sharp}.
Each pole contributes a harmonic sphere of energy $4\pi$.
Along the subsequences of Theorem~\ref{thm:geo}, the two necks
converge to minimizing geodesics of length $\pi/2$ even though
their energies tend to zero.}
\label{fig:symmetric-geodesic-tree}
\end{figure}

In Section~\ref{sec:warped} we give an example on the round sphere
inspired by Topping \cite{Topping}. For an open set of initial maps
the ordinary flow becomes singular in finite time. For the same
data, every limiting tree of \eqref{flow} has exactly two nonconstant
components. The largest neck diameter between them has a sharp
lower bound of $\pi/2$ in the limit (Proposition~\ref{prop:open-class}).
For the family in Proposition~\ref{prop:sharp}, two minimizing arcs
of length $\pi/2$ join the constant base to the two harmonic spheres
(Figure~\ref{fig:symmetric-geodesic-tree}).

\section{The Green metric and the coupled flow}\label{sec:model}

We use the conventions $\Delta_h=\operatorname{div}_h\nabla$ and
$\tau_h(f)=\tr_h\nabla df$, and write $e=|df|_h^2/2$,
$d\mu=e\vol$, $E(f;U)=\mu(U)$ and $E(f)=\mu(\Sigma)$.
All distances and balls on $\Sigma$ refer to $h$ unless indicated.
Fix $0<r_*<1$ so small that the balls of radius $6r_*$ are normal
and strongly convex and that, on each of them, the Hessian of
$\frac12d_h(\cdot,y)^2$ is at least $h/2$ for every $y$ in the ball.

\subsection{Energy packets and the Green metric}
We recall the packet construction of \cite[Section~2]{base}, allowing
the two thresholds to be chosen independently.
Take a nonincreasing smooth $\chi:[0,\infty)\to[0,1]$ equal to one
on $[0,1]$ and zero on $[2,\infty)$. For $P=(p,q)\in\Sigma\times(0,r_*)$
and $f\in H^1(\Sigma,N)$ set
\[
 \chi_P(y)=\chi(d_h(p,y)/q),\quad
 M(P)=\int_\Sigma\chi_P\,d\mu,\quad
 V_P(z)=\frac1{M(P)}\int_\Sigma d_h(z,y)^2\chi_P(y)\,d\mu(y)
\]
with $V_P$ defined only for $M(P)>0$. In that case let $b_P$ minimize $V_P$ on
$\overline B_{2q}(p)$. Strict convexity and the inward derivative at
the boundary give a unique interior minimum, as in
\cite[Proposition~2.2]{base}; the argument there uses only the
measure and therefore applies to $H^1$ maps. Set
$\sigma_P^2=V_P(b_P)$ and
$\rho_P=\sigma_P/q$. The ratio $\rho_P$ distinguishes a distribution spread
over the trial ball from one concentrated at a much smaller scale.

Let $\Gamma_1,\Gamma_2$ be smooth nondecreasing cutoffs with values
in $[0,1]$. They vanish on $[0,m_0]$ and $[0,\rho_-]$, respectively,
and equal one on $[2m_0,\infty)$ and $[\rho_+,\infty)$, where
$0<\rho_-<\rho_+<1/4$. Put
\[
 W(P)=\Gamma_1(M(P))\Gamma_2(\rho_P),\qquad
 d\Lambda(P)=W(P)\frac{dA_h(p)\,dq}{q^3}.
\]
Every weighted integrand is extended by zero when $M\le m_0$.
A packet is \emph{active} if $W(P)>0$. We write $M_f(p,q)$ or $M_t(p,q)$ when the
map or time matters, and similarly for the other moments. For a fixed $H^1$ map the active radii are
bounded away from zero by absolute continuity of the energy integral.
The bound below, in contrast, is uniform on an energy sublevel.

\begin{lemma}\label{lem:mass}
There is a geometric constant $C$ such that
\begin{equation}\label{weight}
 \int d\Lambda\le C E_0^2/(m_0^2\rho_-^2)=:C_W
 \qquad\text{if } E(f)\le E_0 .
\end{equation}
\end{lemma}
\begin{proof}
As in \cite[Lemma~2.3]{base}, every point $z$ in the support of
$\chi_P\mu$ is an admissible comparison point for $b_P$. Averaging
over $z$ gives
\[
 m_0^2\rho_-^2q^2\le M^2\sigma_P^2
 \le \iint d_h(y,z)^2\chi_P(y)\chi_P(z)\,d\mu(y)d\mu(z)
\]
on the active set. Integrate against $W\,dA_h(p)\,dq/q^5$. A pair
at distance $d>0$ contributes only for $q>d/4$, and then only for
$p$ in a set of area $O(q^2)$. Its contribution on the right is at most
$Cd^2\int_{d/4}^\infty q^{-3}\,dq=8C$. This proves \eqref{weight}.
\end{proof}

\paragraph{Choice of the cutoffs.}
By a harmonic plane we mean a harmonic map $\R^2\to N$ of
finite energy; it extends smoothly over infinity to a harmonic
sphere \cite{SU}. As in \cite[Lemma~4.1]{base}, we need a block of
packets of weight one for every nonconstant harmonic plane $Q$ of
energy at most $E_0$, but now also when the limiting measure contains
point masses in addition to $\mu_Q$. Normalize $Q$ by a similarity so
that $|dQ(0)|=\max|dQ|=1$; the maximum is attained because $Q$ is
smooth at infinity. The interior estimate in that lemma gives
$\delta=\delta(N)>0$ with $|dQ|\ge1/2$ on $B_{4\delta}$. Let
\[
 \mathcal P=\{(p,q): |p|\le\delta/4,\quad 2\delta/3\le q\le3\delta/2\}.
\]
For any measure dominating $\mu_Q$ of total mass at most $E_0$,
\begin{equation}\label{block}
 M\ge\pi q^2/8,\qquad \rho^2\ge\pi q^2/(16E_0)
                       \qquad ((p,q)\in\mathcal P).
\end{equation}
Indeed the density on $B_q(p)$ is at least $1/8$ in the sense of
measures, and $\int_{B_q(p)}|y-z|^2dy\ge\pi q^4/2$ for every
$z$. In particular the atoms may move the minimizer without spoiling
the bound. Choose $2m_0$ and $\rho_+^2$ strictly below the respective
lower bounds in \eqref{block} at $q=2\delta/3$, where they are
smallest. If there are no such planes this constraint is void.
We call a compact set of parameters
of positive $dp\,dq/q^3$ measure on which $M>2m_0$ and $\rho>\rho_+$,
and hence $W=1$, a \emph{strict block}.

Each active packet contributes to the metric at its own center $b_P$
and scale $q$. Write $H_t$ for the heat kernel of $h$. The mean-zero Green function,
smoothed for time $q^2$ in its first argument, and its exponential are
\[
 K_q(x,b)=\int_{q^2}^\infty (H_t(x,b)-|\Sigma|_h^{-1})\dd t,
 \qquad G_q(x,b)=\exp(4\pi K_q(x,b)).
\]
The factor $4\pi$ converts the logarithmic singularity of the Green
function into an inverse square. Indeed, for $R=d_h(x,b)$ we have
$G_q(x,b)\asymp(q+R)^{-2}$ by \eqref{kernel} below. Thus the disk
$B_q(b)$ has diameter of order one in $G_qh$. On $q\le R\le r_*$,
in geodesic polar coordinates with $s=\log(R/q)$, the metric $G_qh$
is uniformly comparable to the flat cylinder metric $ds^2+d\theta^2$.
We modify this metric by a logarithmic factor before summing over
the packets. For $\kappa>0$ put
\begin{equation}\label{eq:metric}
\begin{gathered}
 J_q(x,b)=\frac{G_q(x,b)}{1+\log(1+(q^2G_q(x,b))^{-1})},\\
 w_f(x)=1+\kappa\int J_q(x,b_P)\,d\Lambda(P),\qquad
 a_f=w_f^{-1}.
\end{gathered}
\end{equation}
For $R\gg q$ the denominator in \eqref{eq:metric} is $2s+O(1)$.
The power of $s$ comes from the scaling of the $L^2$ norm of map
variations. On a cylinder with metric $\omega(s)(ds^2+d\theta^2)$,
a variation $V(s/M,\theta)$ supported on $M<s<2M$ has squared
$L^2$ norm
\[
 \int_1^2\int_{S^1}|V(x,\theta)|^2 M\omega(Mx)\dd\theta\dd x .
\]
This norm is independent of $M$ for every $V$ precisely when
$\omega(s)=C/s$. In particular, for $g=s^{-1}(ds^2+d\theta^2)$
and $v(s,\theta)=c(s/M)$ on the same cylinder,
\[
 M^2\|\tau_g(v)\|_{L^2(g)}^2
     =2\pi\int_1^2 x|\nabla_x c'(x)|^2\dd x .
\]
Thus a tension norm of order $o(M^{-1})$ forces the covariant
acceleration of $c$ to tend to zero in $L^2(1,2)$. The difficulty
on an actual neck is to obtain this rate in the presence of all the
other packets and to control the angular derivatives.

\subsection{Local dilations and the energy law}
Let $T_f=f^*g_N-eh$ be the stress tensor of $f$, which is trace free
since $\Sigma$ has dimension two. In the Euclidean plane write $R=|x|$
and $Y=\chi(R/r)R\partial_R$. Only the derivative of the
cutoff contributes to the pairing
\[
 -\int T_f:\nabla Y\,dx
 =\frac12\int -\frac Rr\chi'(R/r)
       \left(|f_R|^2-R^{-2}|f_\theta|^2\right)\,dx .
\]
The right-hand side is a weighted difference of the radial and
angular energies on $r<R<2r$.
We place the center at $b_P$ and include all radii between $q$ and $r_*$.
We abbreviate $\tau_h(f)$ to $\tau$ and fix $\xi>0$.
For $q<r<r_*$ define, with $R=d_h(x,b_P)$,
\[
 Y_{b_P,r}=\chi(R/r)\nabla_h(R^2/2),\qquad
 d\Theta(P,r)=d\Lambda(P)\frac{dr}{r(1+\log(r_*/q))}.
\]
Extend the vector field by zero outside its support. Set
\begin{align*}
 X_f&=\xi\int P_f(b_P,r)Y_{b_P,r}\,d\Theta,\\
 P_f(b,r)&=-\int_\Sigma T_f:\nabla Y_{b,r}\vol
 =\int_\Sigma\ang{\tau,df(Y_{b,r})}\vol .
\end{align*}
The second identity follows from $\operatorname{div}T_f=\ang{\tau,df}$;
the first defines $P_f$ even for $H^1$ maps. The normalization in
$d\Theta$ gives $\int d\Theta\le\int d\Lambda$. Inserting \eqref{flow}
in the first variation of $E$ now gives
\begin{equation}\label{law}
 -E'(t)=\D(t):=\int_\Sigma a_f|\tau_h(f)|^2\vol
              +\xi\int |P_f(b_P,r)|^2\,d\Theta.
\end{equation}
Thus both terms in the equation decrease the energy.
Equivalently $\partial_t f=\mathcal M_f\tau$, where on $L^2(dA_h)$ sections
\[
 \mathcal M_f=a_f I+\xi\int df(Y_{b_P,r})\otimes_{L^2}df(Y_{b_P,r})\,d\Theta.
\]
The tensor $u\otimes_{L^2}u$ acts by $v\mapsto(u,v)_{L^2}u$.
At each smooth map this positive operator has a bounded inverse. The
flow is the negative energy gradient for the inner product given by
$\mathcal M_f^{-1}$; its stationary maps are exactly the harmonic maps.

Let $F'_t=-X_{f(t)}\circ F_t$ and $F_0=\mathrm{id}$. The map
$v(t)=f(t)\circ F_t$ satisfies $v_t=\tau_{F_t^*(w_f h)}(v)$.
Thus eliminating the transport pulls back the metric as well. Since
$F_t$ is isotopic to the identity, this change of variables fixes the
point of Teichm\"uller space represented by $h$.

\section{Global existence and the rate of concentration}\label{sec:records}

\subsection{Local existence and continuation}

We first estimate the coefficients of \eqref{flow} when the active
radii are bounded away from zero.
Write $R_x=q+d_h(x,b)$ and $H_x=1+\log(R_x/q)$ for fixed $b,q$.
Uniformly on $\Sigma$,
\begin{equation}\label{kernel}
 G_q(x,b)\asymp R_x^{-2},\qquad
 J_q(x,b)\asymp\frac{1}{R_x^2 H_x},\qquad
 |\nabla_x^kJ_q(x,b)|\le C_k R_x^{-k}J_q(x,b)\quad(k\ge1).
\end{equation}
Indeed $K_q=-(2\pi)^{-1}\log R_x+O(1)$ by
\cite[Lemma~5.1]{base}. The differentiated heat parametrix \cite{MP} gives
$|\nabla_x^kH_t|\le C_kt^{-1-k/2}\exp(-d_h(x,b)^2/(Ct))+C_k$ for
$0<t\le1$ (expand to order greater than $k+2$). Integration and
exponential decay at large times give
$|\nabla_x^k K_q|\le C_k R_x^{-k}$ for $k\ge1$.
Finally $J_q=q^{-2}F(\log(q^2G_q))$, where
$F(s)=e^s/(1+\log(1+e^{-s}))$. All derivatives of
$\log(1+e^{-s})$ of positive order are bounded, whence $|F^{(k)}|\le C_kF$.
This proves \eqref{kernel}, including the logarithmic factor.

In particular $R_y\le A R_x$, $A\ge1$, implies
$J_q(x,b)\le C A^2(1+\log A)J_q(y,b)$. Whenever this comparison of
distances holds for all active packets, integration gives the same
upper bound for $w(x)/w(y)$. Also, if $q+d_h(x,b_P)\ge c l$ for all
active packets, $0<l<r_*$, then $a(x)\ge c'l^2$ by \eqref{weight}.
Conversely, suppose that a set of packets has $\Lambda$-measure
at least $c>0$, with $c l\le q\le C l$ and $d_h(b_P,x_0)\le C l$ for
a fixed point $x_0$.
For $x\in B_{Rl}(x_0)$ we have $R_x\le C_R l$ and $H_x\le C_R$ on
this set. Thus $w(x)\ge c_Rl^{-2}$ and $a(x)\le C_Rl^2$.

If all active packets have $q\ge l$, we obtain
\begin{equation}\label{regular}
 \begin{aligned}
 cl^2\le a\le1,\qquad &|\nabla^ka|\le C_k a l^{-k},\\
 \|X\|_{C^1}\le C\min\{1,\sqrt{\D}\},\qquad&
 |\nabla^k X|\le C_k l^{1-k}\qquad(k\ge1).
 \end{aligned}
\end{equation}
Indeed $|\nabla^kw|\le C_k l^{-k}w$ by \eqref{kernel}, so one may
differentiate $aw=1$. For the second line use
$\|\nabla^kY_{b,r}\|_\infty\le C_k r^{1-k}$,
$|P_f(b,r)|\le CE_0$, and $\int d\Theta\le C_W$; Cauchy--Schwarz
and \eqref{law} give the bound by $\sqrt{\D}$. In particular the
$C^1$ bound for $X$ does not require a lower bound on active radii.

To solve \eqref{flow} locally for $H^3$ initial data, embed $N$
isometrically in Euclidean space and let $\pi_N$ be the nearest point
projection onto $N$ in a tubular neighborhood. Define the energy
density and the stress tensor of ambient maps by the same formulas.
On a bounded $H^3$ ball, $M(p,q)\le Cq^2$. Since
$\|\mu_u-\mu_v\|_{\rm TV}\le
\tfrac12(\|du\|_2+\|dv\|_2)\|du-dv\|_2$,
no $q<l$ is active on a fixed $H^1$ neighborhood of this ball for
some $l>0$. For $q\ge l$ the proof of \cite[Proposition~3.2]{base}
applies to $a$ and $X$ alike: the Hessian of $V_P$ is uniformly
invertible at its minimum for $M\ge m_0/2$, the cutoffs avoid division
by zero, and $T_f$ is quadratic in $df$. Both coefficient maps are
therefore smooth into every $C^k$ with bounded derivatives of each
order there, and $a$ has a uniform positive lower bound.

To include the drift in the local theory of \cite[Section~3]{base},
put $Z_T=C([0,T];H^3)\cap L^2(0,T;H^4)\cap H^1(0,T;H^2)$.
Freeze $a_0=a(f_0)$. For an input $u$ with $u(0)=f_0$ solve
$(\partial_t-a_0\Delta_h)v=F(u)$, $v(0)=f_0$, where
\[
 F(u)=(a(u)-a_0)\Delta_h u
       -a(u)D^2\pi_N(u)[du,du]_h+du(X(u)).
\]
For $T\le1$ we have
$\|v\|_{Z_T}\le C(\|f_0\|_{H^3}+\|F(u)\|_{L^2H^2})$.
Indeed $A=1-a_0\Delta_h$ is positive self-adjoint in
$L^2(a_0^{-1}dA_h)$ with $D(A^{k/2})=H^k$ for $0\le k\le4$,
by elliptic regularity and interpolation. Test the equation for
$z=e^{-t}v$ against $A^3z$ on finite spectral sums and pass to the
limit; the equation then bounds $v_t$ in $L^2H^2$.

On a fixed large ball of inputs in $Z_T$,
$\|u-f_0\|_{C H^2}\le\sqrt T\|u_t\|_{L^2H^2}$, also for differences
with zero trace. This keeps $u$ in the tube and gives
$\|a(u)-a_0\|_{C_t C_x^2}=O(\sqrt T)$ with Lipschitz constant
$O(\sqrt T)$ in $Z_T$. Since $\Delta_h u$ is bounded in $L^2H^2$
and the two lower-order terms are locally Lipschitz from $H^3$ to
$H^2$, $F$ has size and Lipschitz constant $O(\sqrt T)$ in $L^2H^2$.
The linear estimate gives a contraction, with existence time uniform
on bounded sets of $H^3$. Uniqueness follows by the same estimate
on short subintervals.
At the fixed point $n=u-\pi_N(u)$ satisfies
\[
 (\partial_t-a\Delta_h-X)|n|^2=-2a|dn|^2,
\]
since the image of $D\pi_N(u)$ is orthogonal to $n$. Hence $n=0$ by the
maximum principle, and $u$ solves \eqref{flow}.

For later use, on any interval where $q\ge l$ on the active set and
$\|df\|_\infty\le M$, spatial differentiation gives, for $k\ge2$,
\begin{equation}\label{gs-higher}
 Y_k'+c_lY_{k+1}\le C_{k,l,M}(1+Y_k),\qquad Y_k=\|f\|_{H^k}^2 .
\end{equation}
Indeed, after one integration by parts the commutators with $a$
involve at most $k$ derivatives of $f$, by \eqref{regular}.
In particular $\|df(X)\|_{H^{k-1}}\le C_{k,l}\|f\|_{H^k}$; the
quadratic term satisfies the same estimate with a constant depending
also on $M$, by the tame product estimates. Pair with the $H^{k+1}$
norm and absorb. Spatial difference quotients justify the estimate
successively, starting at an interior time with $Y_4<\infty$.
Iteration and the equation give smoothness for $t>0$.

\paragraph{Continuation by local energy.}
There exists $\varepsilon_{\rm reg}>0$ such that a finite maximal
time $T$ is impossible if for some $s<T$ and $0<l<r_*$,
\[
 \sup_{s<t<T}\sup_{x\in\Sigma} E(f(t);B_{4l}(x))
 \le\varepsilon_{\rm reg}.
\]
Choose $\varepsilon_{\rm reg}<m_0$. Then no $q\le l$ is active.
In the proof of \cite[Lemma~3.5]{base} change the spatial scale from
$l$ to $l^2$ and use $d\theta/dt=a(x_0,t)/l^4$ at $x_0$. In rescaled
normal coordinates the map $v$ satisfies
\[
 v_\theta=b\tau_g(v)+dv(Z),\qquad
 b=a/a(x_0,t),\qquad Z=l^2 X/a(x_0,t),
\]
where $g$ is the pullback of $l^{-4}h$ and $X$ is expressed in the
original normal coordinates. By \eqref{regular}, $b$ is uniformly
elliptic on $B_4$, and $b,Z$ are bounded in spatial $C^1$. The
factor $l^2$ compensates for the possible size of $a(x_0,t)^{-1}$.

In Bochner's inequality for $e_v=|dv|_g^2/2$ the only new terms
are $Z(e_v)$ and a contraction of $\nabla Z$ with $v^*g_N$. Thus
$(\partial_\theta-b\Delta_g-Z)e_v\le C(e_v+e_v^2)$.
The point selection in \cite[Lemma~3.5]{base} gives
$e_v\le C/R^2$ at the top center of every interior backward cylinder
of radius $R\le1$: the final rescaling only decreases the drift,
and the mean value inequality \cite{Moser} with bounded first-order
terms gives the same contradiction $1\le C\varepsilon_{\rm reg}$.
We take the threshold small enough also for the flat cylinders in
Section~\ref{charts}, with $1/2\le b\le2$, $|db|\le1$ and
$\|Z\|_{C^1_x}\le1$. For fixed $l$, $d\theta/dt$ is bounded below,
so one $R>0$ suffices near $T$. This bounds $df$, and
\eqref{gs-higher} with $k=3$ gives continuation.

\subsection{Harmonic limits at the first concentration scales}
We adapt the first crossing and persistence argument of
\cite[Lemma~4.3 and Proposition~4.6]{base}. With a cutoff fixed in
space, the drift would contribute a term of size $\|X\|_\infty/l$ on
a disk of radius $l$. Moving the center of the cutoff cancels the
constant part of the drift.

\paragraph{Energy transport in moving coordinates.}
For any smooth time-dependent scalar test $\psi$,
\begin{equation}\label{moving-test}
 \begin{aligned}
 \frac{d}{dt}\int\psi\,d\mu
 &=\int(\psi_t-d\psi(X))\,d\mu+\int\psi T_f:\nabla X\vol\\
 &\quad-\int\psi a|\tau|^2\vol-\int a\ang{\tau,df(\nabla\psi)}\vol .
 \end{aligned}
\end{equation}
Indeed the contribution of $df(X)$ to $\partial_t e$ is
$\operatorname{div}(eX)+T_f:\nabla X$, and integration by parts in
the remaining term gives the second line. Move $p$ by $p'=-X(t,p)$
and parallel transport an orthonormal frame $I_t$ along $p$. Set
$\Psi_t(y)=\exp_{p(t)}(lI_ty)$ at fixed scale $l$, with $Rl$ below
the normal radius. For $\zeta\in C_c^\infty(B_R)$ extend
$\psi(t,\Psi_t(y))=\zeta(y)$ by zero. Then
\[
 |\nabla\psi|\le C_\zeta/l,\qquad
 |\psi_t-d\psi(X)|\le C_\zeta\|X\|_{C^1}.
\]
In fact $\partial_t\Psi_t+X\circ\Psi_t$ vanishes at $y=0$, and its
$y$-derivative is at most $C_R l\|X\|_{C^1}$ by smoothness of the
exponential map and parallel transport. Write
\[
 D_J=\int_J\D(t)\dd t,\qquad
 A_J=\int_J(\D(t)+\sqrt{\D(t)})\dd t,\qquad
 \beta_R(t)=l^{-2}\sup_{\Psi_t(B_R)}a(t,\cdot).
\]
For $\nu_t=\Psi_t^*\mu_t$ and $J=[s,s']$, Cauchy--Schwarz in
\eqref{moving-test} and \eqref{regular} give
\begin{equation}\label{test-bound}
 |\nu_{s'}(\zeta)-\nu_s(\zeta)|
 \le C_\zeta\left(A_J+\int_J\sqrt{\beta_R(t)\D(t)}\dd t\right).
\end{equation}
The estimate also holds in isothermal coordinates for
$\Psi_t(y)=z(t)+ly$, $z'=-X(t,z)$: the drift in the new coordinates
is $l^{-1}(X(t,z+ly)-X(t,z))$, bounded in spatial $C^1(B_R)$ by
$C_R\sqrt{\D}$. No bound on the displacement in units of $l$ is
needed.

\paragraph{The first crossing.}
We apply \eqref{test-bound} at the first time a disk of a given
radius carries a prescribed mass. Fix
$0<m_{\rm c}<\min\{m_0,\varepsilon_{\rm reg},\varepsilon_{\rm ell}\}$,
where $\varepsilon_{\rm ell}$ is the small-energy threshold for
the interior estimate \cite[Lemma~2.1]{WWZ}
\[
 \|v-v_{B_1}\|_{W^{2,2}(B_1)}
 \le C\big(\|dv\|_{L^2(B_2)}+\|\tau_{\rm flat}(v)\|_{L^2(B_2)}\big).
\]
Here $v_{B_1}$ is the ambient Euclidean average on $B_1$. Write $T\le\infty$
for the maximal time, $l_n=r_*e^{-n}$, and let $t_n$ be the first
time $\max_p M_t(p,l_n)=m_{\rm c}$, if it exists. Discard finitely many
initial scales so that all initial maxima are below $m_{\rm c}$.
The maxima are continuous in time and nondecreasing in radius.
Thus if arbitrarily fine levels are attained, $t_n\uparrow T$,
since $df$ is bounded on compact time intervals. This necessarily
occurs for $T<\infty$: a level never reached would give the
continuation criterion with $l=l_n/4$.

At $t_n$ choose a maximizing center and move its normal chart
backwards in time at the fixed scale $l_n$. Since $m_{\rm c}<m_0$, no
packet of radius $\le l_n$ is active up to and including $t_n$.
Thus, writing $B(t)=a(t,p(t))/l_n^2$,
we have by \eqref{regular}
\[
 B(t)\ge c,\qquad l_n^{-2}a(t,\Psi_t(y))\asymp_R B(t)
 \quad (|y|\le R).
\]
For every fixed $s\in(0,T)$ we claim $\int_s^{t_n}B(t)\dd t\to\infty$.
This follows at once for $T=\infty$. If $T<\infty$ and these integrals
were bounded along a subsequence, we could apply \eqref{test-bound} with
$\zeta(y)=\chi(|y|)$ from any fixed $S\in(s,T)$ to $t_n$.
The mass at $S$ is $O_S(l_n^2)$, so that
\[
 m_{\rm c}\le O_S(l_n^2)+C\big(A_{[S,T)}+\sqrt{D_{[S,T)}}\big).
\]
By \eqref{law} the right-hand side tends to zero as $n\to\infty$ and
then $S\uparrow T$, a contradiction.

Choose $u_n$ by $\int_{u_n}^{t_n}B(t)\dd t=1$. Then $u_n\to T$,
$t_n-u_n\le c^{-1}$ and $A_{[u_n,t_n]}\to0$ by \eqref{law}.
The same test shows that the mass is $m_{\rm c}+o(1)$ throughout this
interval. Averaging with respect to $B(t)\dd t$ gives a time $s_n$
in it with $\D(s_n)/B(s_n)\le D_{[u_n,t_n]}$. For
$g_n=l_n^{-2}\Psi_{s_n}^*h$ and $v=f(s_n)\circ\Psi_{s_n}$,
\[
 \int_{B_R}|\tau_{g_n}(v)|^2\,dA_{g_n}
 = l_n^2\int_{\Psi_{s_n}(B_R)}|\tau_h(f)|^2\vol
 \le C_R\D(s_n)/B(s_n)=o(1).
\]
Every sufficiently small fixed subdisk in $B_R$ has energy at
most $m_{\rm c}$, since its image lies in an $l_n$-ball. The interior
estimate applies uniformly: passing to a subsequence of centers
and frames, the changes from these normal coordinates to scaled
isothermal coordinates converge smoothly on compact sets to a
similarity. The corresponding conformal factors are uniformly
bounded above and below. A finite covering on each compact disk
and diagonal extraction give strong $H^1_{\loc}$ convergence to
a finite-energy harmonic plane, nonconstant because its cutoff mass
is $m_{\rm c}$.

\subsection{Packet persistence and concentration depth}
Let $\mathcal P$ be a strict block for the limiting plane, expressed in
the coordinates just used. At time $t$ associate to $(y,q)\in\mathcal P$ the
physical packet $(\Psi_t(y),l_n q)$. Its radius is comparable to
$l_n$, and the parameter volume of the block converges uniformly in
$t$ to $\int_{\mathcal P}dy\,dq/q^3>0$. We claim that there exists
$\delta>0$ such that, for all sufficiently large $n$ in this
subsequence, all these packets have weight one
at every time $t$ joined to $s_n$ by an interval $J$ with $A_J\le\delta$.

We use the moment comparison of \cite[Section~4]{base} in moving
coordinates. Choose $R$ to contain all supports and
all candidate barycenters in the block, with a fixed margin. The
cutoffs and their products with the squared rescaled distance to a
candidate center converge uniformly in the parameters to their
Euclidean counterparts. By convexity we may minimize over the same
closed disk for every packet. A finite uniform approximation of these
test families, together with the energy bound, gives uniform convergence
of the masses and minimum second moments from convergence on fixed
smooth tests. Division by $M q^2$ in the rescaled variables is harmless
on a strict block. In particular $M>2m_0$ and $\rho>\rho_+$ with
uniform margins at $s_n$.

If the claim failed, we could pass to intervals with $A_J\to0$ and
stop at the first equality in either inequality, moving from $s_n$
in the appropriate direction. Such a contact is attained by continuity
and compactness of $\mathcal P$. Up to and including contact, the block has
weight one. Its barycenters lie at distance $O(l_n)$ from $p(t)$.
Hence the upper bound for $a$ after \eqref{kernel} gives $\beta_R\le C_R$
throughout the interval. By \eqref{test-bound} each fixed test changes
by $o(1)$, also at contact. The moment comparison gives the same strict
margins up to $o(1)$, a contradiction.

If $T<\infty$, choose one $s<T$ so that $A_{[s,T)}<\delta$, possible
by \eqref{law} and Cauchy--Schwarz. At this fixed time the block
has masses at least $2m_0$ for all large $n$, whereas every such
mass is $O_s(l_n^2)$. This contradiction gives $T=\infty$. Together
with the local theory it completes the proof of Theorem~\ref{main}.

\begin{proposition}\label{prop:depth}
For every solution as in Theorem~\ref{main} there is a constant $C$,
which may depend on the solution, such that for all $t\ge0$ the
concentration depth defined in \eqref{def:depth} satisfies
\begin{equation}\label{depth}
 L(t)\le C\left(1+\int_0^t\sqrt{\D(s)}\dd s\right).
\end{equation}
In particular $L(t)=o(\sqrt t)$ as $t\to\infty$.
\end{proposition}
\begin{proof}
If only finitely many levels are reached there is nothing to prove.
Otherwise, for some $\delta_0>0$ and $K<\infty$, all sufficiently
large $k>n$ satisfy
\[
 A_{[t_n,t_k]}\le\delta_0\quad\Longrightarrow\quad k-n\le K.
\]
Indeed, in the contrary case take $n\to\infty$, $k-n\to\infty$
with $A_{[t_n,t_k]}\to0$ and carry out the preceding extraction at
levels $k$. The interval joining $s_k$ to $t_n$ also has vanishing
$A$ since $A_{[u_k,t_k]}\to0$. Persistence yields a packet of mass
at least $2m_0$ at $t_n$ with radius $O(l_k)=o(l_n)$, contrary to
the definition of $t_n$ and monotonicity in radius.

Partition the range of $A_{[0,s]}$, $0\le s\le t$, into intervals of
length $\delta_0$. Each contains at most $K+1$ sufficiently late levels,
so the number reached by $t$ is bounded by $C(1+A_{[0,t]})$. Since
all levels with $l_n>\lambda(t)$ have been reached, the same bound
holds for $L(t)$. Absorbing $\int_0^t\D\le E_0$ proves \eqref{depth}.
Finally,
$\int_S^t\sqrt{\D(s)}\dd s\le\sqrt{tD_{[S,\infty)}}$.
Divide by $\sqrt t$, let $t\to\infty$ and then $S\to\infty$ to
obtain $L(t)=o(\sqrt t)$.
\end{proof}

\section{Bubble trees at prescribed times}\label{tree}

\subsection{Local convergence away from concentration points}\label{charts}
Fix any sequence $t_j\to\infty$. As in \cite[Proposition~5.3]{base}
we shall estimate the unweighted tension only on compact subsets of
a chart away from its concentration points. For the present equation
the chart moves with the drift. We end the interval of comparison at
$t_j$, so that the parabolic estimate also gives uniform convergence
on those compact sets.

In an isothermal coordinate $z$ with $h=e^{2\omega}|dz|^2$, consider
either a fixed coordinate disk $U$ with $\Psi_j(y)=z_0+y$ whose image
is compactly contained in the coordinate patch, or
\[
 U=\R^2,\qquad \Psi_j(y)=z_j+l_jy,\quad
 z_j\to z_0,\quad l_j\downarrow0 ,
\]
where $z_0$ is interior. In the latter case $\Psi_j$ is understood
on each fixed compact set for large $j$. In the former case put
$z_j=z_0$, $l_j=1$.
Put $v_j=f(t_j)\circ\Psi_j$. After extraction, in a fixed isometric
embedding of $N$,
\[
 v_j\rightharpoonup Q\quad\text{in }H^1_{\loc}(U),\qquad
 \mu_{v_j}=\tfrac12|dv_j|^2\,dy\rightharpoonup\mu
 \quad\text{against }C_c(U).
\]
The equality $\mu_{v_j}=\Psi_j^*\mu_{f(t_j)}$ is exact.

\begin{proposition}\label{prop:chartlimits}
Choose $\epsilon>0$ so that $8\epsilon$ is below $m_0$, the elliptic
small-energy threshold in \cite[Lemma~2.1]{WWZ}, and the parabolic
threshold for normalized cylinders in Section~\ref{sec:records}.
Set $S=\{x\in U:\mu(\{x\})\ge\epsilon\}$. Then $Q$ is smooth and harmonic on
$U$, $S$ has at most $E_0/\epsilon$ elements, and
\begin{equation}\label{prescribed}
 v_j\to Q\quad\text{in }(C^0\cap H^1)_{\loc}(U\setminus S),
 \qquad
 \mu=\mu_Q+\sum_{x\in S}\mu(\{x\})\delta_x.
\end{equation}
These conclusions hold on the original surface as well.
\end{proposition}

\begin{proof}
The energy bound gives the asserted bound on the cardinality of $S$,
so $U\setminus S$ is open.
Take $K\Subset U_1\Subset V\Subset U\setminus S$ with $V$ bounded.
Choose finitely many disks $B_{r_i}(y_i)$ covering $\overline U_1$
with $\overline B_{4r_i}(y_i)\subset V$ and
$\mu(\overline B_{4r_i}(y_i))<2\epsilon$. Let $0\le\psi_i\le1$ be
smooth, supported in $B_{4r_i}(y_i)$ and equal to one on $B_{2r_i}(y_i)$.
Thus $\mu_{v_j}(\psi_i)<3\epsilon$ for large $j$.

Move $z(t)$ by $z'=-X(t,z)$ with $z(t_j)=z_j$. On $[t_j-A,t_j]$,
for fixed $A>0$ and large $j$, the displacement is at most
$C\sqrt{A d_j}$ by \eqref{regular}, where
$d_j=\int_{t_j-A}^\infty\D(t)\,dt\to0$. Thus the charts
$\Psi_t(y)=z(t)+l_jy$ remain defined on $\overline V$. With
$v(t)=f(t)\circ\Psi_t$, conformal covariance gives
\[
 \partial_t v=\beta\tau_{\rm flat}(v)+dv(Z),\quad
 \beta=l_j^{-2}(ae^{-2\omega})\circ\Psi_t,\quad
 Z(y)=l_j^{-1}\big(X(t,z(t)+l_jy)-X(t,z(t))\big).
\]
Here $\|Z\|_{C^1(V)}\le C_V\sqrt{\D(t)}$ and
$\int_V\beta|\tau_{\rm flat}(v)|^2\,dy\le\D(t)$.
Put $B(t)=\sup_V\beta(t,\cdot)$. Starting at $t_j$, go back to
the time $u_j$ at which $\int_{u_j}^{t_j} B=1$, or put $u_j=t_j-A$ if
the integral does not reach one on $[t_j-A,t_j]$. For $u_j\le t\le t_j$ and
$\psi\in C_c^\infty(V)$,
\begin{equation}\label{eq:chart-transport}
 |\mu_{v(t)}(\psi)-\mu_{v_j}(\psi)|+\|v(t)-v_j\|_{L^2(V)}
 \le C_{\psi,V}\big(d_j+\sqrt{d_j}+\sqrt{A d_j}\big).
\end{equation}
Indeed the flat local energy identity, as in \eqref{test-bound}, bounds
the absolute derivative of the first integral by
$C_{\psi,V}(\D+\sqrt{B\D}+\sqrt{\D})$. For the second term,
$\|\partial_t v\|_{L^2(V)}\le\sqrt{B\D}+C_V\sqrt{\D}$.
Integration and Cauchy--Schwarz give \eqref{eq:chart-transport}.

In particular $\mu_{v(t)}(\psi_i)<4\epsilon$ throughout the interval.
Every point of $U_1$ lies in a disk of the cover and hence has a
neighborhood of uniform radius on which one $\psi_i$ is one. The
physical image of that neighborhood contains an $h$-ball of radius
$c l_j$ centered at the image point $x$. Consequently, for every
active packet $P=(p,q)$,
\[
 R_x:=q+d_h(x,b_P)\ge c' l_j,\qquad x\in\Psi_t(U_1).
\]
Otherwise $B_{2q}(p)\subset B_{4q+d_h(x,b_P)}(x)$ would have mass
below $m_0$. By \eqref{kernel} and \eqref{weight}, $w_f(x)\le C l_j^{-2}$.
Moreover for $y\in\Psi_t(V)$ we have $R_y\le R_x+C_Vl_j\le C'R_x$.
The one-sided kernel comparison gives $J_q(x,b_P)\le C J_q(y,b_P)$.
After integration this yields $w_f(x)\le C w_f(y)$. Thus
\begin{equation}\label{eq:chart-comparison}
 \inf_{U_1}\beta(t,\cdot)\ge c,\qquad
 \inf_{U_1}\beta(t,\cdot)\ge c B(t).
\end{equation}
The constants are independent of $A$ for all sufficiently large $j$
depending on $A$. The first bound prevents the interval from being too
long; the second allows us to estimate both transport and tension on it.

Choose $A>1/c$. Then $\int_{u_j}^{t_j}B=1$. Averaging $\D/B$
against $B(t)\,dt$ gives a time $s_j\in[u_j,t_j]$ such that
\[
 \int_{U_1}|\tau_{\rm flat}(v(s_j))|^2\,dy
 \le C\D(s_j)/B(s_j)\le C d_j.
\]
Each point of $U_1$ has a disk compactly contained there on which
some $\psi_i$ is one. On such disks the interior estimate
\cite[Lemma~2.1]{WWZ} gives local $W^{2,2}$ bounds.
Thus, after extraction, $v(s_j)$ converges
strongly in $H^1_{\loc}(U_1)$ to a harmonic map. The $L^2$ estimate
in \eqref{eq:chart-transport} identifies this map with $Q$.
The same formula with $\psi=\zeta^2$, $\zeta\in C_c^\infty(U_1)$,
gives $\|\zeta\,dv_j\|_2\to\|\zeta\,dQ\|_2$. The weak convergence
therefore improves to strong convergence on $K$. The limit is
independent of the extraction, so the assertion holds along the
original weakly convergent subsequence.

For local uniform convergence, fix $y_0\in K$ and use
$d\theta=\beta(t,y_0)\,dt$ on the same interval. Its $\theta$-length
is at least $c$. On $U_1$ the spatial logarithmic derivative of
$\beta$ is uniformly bounded: differentiate the kernel using
\eqref{kernel} and $R_x\ge c'l_j$. Also $Z/\beta(t,y_0)$ is bounded
in $C^1$ by \eqref{regular} and \eqref{eq:chart-comparison}.
Choose a fixed small disk about $y_0$ in $U_1$ on which a $\psi_i$
equals one. Shrink its radius $r$ uniformly for $y_0\in K$ so that
$r^2<c$ and, on scaling its backward cylinder to unit size, the
coefficient $\beta/\beta(t,y_0)$ lies in $[1/2,2]$ with spatial
derivative bounded by one and the rescaled drift has $C^1$ norm at
most one. The energy on each slice is below $4\epsilon$. The
Bochner and mean value argument of Section~\ref{sec:records}
bounds $|dv_j(y_0)|\le C/r$ at the top of the cylinder. This proves
local equicontinuity and hence local uniform convergence to $Q$.

Finally, exhausting $U\setminus S$ gives the measure formula, and the removable
singularity theorem \cite{SU} extends $Q$ over $S$, and also over
infinity if $U=\R^2$. A finite atlas gives the assertion on $\Sigma$.
\end{proof}

The intermediate times $s_j$ may depend on $K$. All limits in
\eqref{prescribed}, including the convergence of the energies, are
at the original times $t_j$.

\subsection{Extraction of harmonic spheres}

We adapt the choice of radii in \cite[Section~2]{WWZ}, using
\eqref{prescribed} at each new scale in place of a global tension bound.

\begin{lemma}\label{lem:atom-sphere}
Every atom of mass $M>0$ in \eqref{prescribed} gives a nonconstant
harmonic sphere of energy at most $M$ in a finer chart whose center
tends to the atom and whose radius tends to zero in the given coordinates.
\end{lemma}

\begin{proof}
Translate the atom to $0$ and put $\eta=\epsilon/2$. There are radii
$\delta_j\downarrow0$ and numbers $k_j\to\infty$ such that
\[
 \mu_{v_j}(B_{\delta_j})\longrightarrow M,\qquad
 \mu_{v_j}(B_{\delta_j/k_j})\longrightarrow M .
\]
Indeed, first choose two sequences of continuity radii tending to zero
whose ratio tends to infinity, then take a diagonal subsequence.
For $r\ge0$ small consider the maximum of $\mu_{v_j}(B_r(y))$ over
$y\in\overline B_{\delta_j/2}$. It depends continuously on $r$ since
the measures have smooth densities. Let $r_j$ be the first radius at
which this maximum equals $\eta$, and take a maximizing center $y_j$.
Then $r_j\le\delta_j/k_j$. The maximizing disk lies inside
$B_{\delta_j}$ and must meet $B_{\delta_j/k_j}$, since the difference
of the two disk masses tends to zero. Hence $|y_j|\le2\delta_j/k_j$.

The maps $v_j(y_j+r_j\,\cdot)$ are defined on expanding disks. Their
limiting measure has mass at least $\eta$ on $\overline B_1$, and
total mass at most $M$, since any fixed disk pulls back inside
$B_{\delta_j}$. Every open disk of radius less than one in the new
coordinates has limiting mass at most $\eta$ by maximality and weak
convergence: its center pulls back into $B_{\delta_j/2}$ for large $j$.
There can be no atom, since every atom has mass at least
$\epsilon>\eta$ by Proposition~\ref{prop:chartlimits}. The positive
mass on $\overline B_1$ therefore belongs to a nonconstant harmonic
plane, which extends over infinity to the required sphere.
\end{proof}

Write $\hbar_N$ for the infimum of the energies of nonconstant harmonic
spheres, with $\inf\varnothing=+\infty$. The energy gap \cite{SU} gives
$\hbar_N>0$. By Lemma~\ref{lem:atom-sphere} every atom has mass at
least $\hbar_N$.

\paragraph{Separation of charts.}
For a chart with physical center $b_j$ and length $\sigma_j\to0$ use
coordinates $z=z(b_j)+e^{-\omega(z(b_j))}\sigma_j y$.
Call two such charts orthogonal if
\[
 \frac{\sigma_j}{\sigma'_j}+\frac{\sigma'_j}{\sigma_j}
 +\frac{d_h(b_j,b'_j)^2}{\sigma_j\sigma'_j}\longrightarrow\infty.
\]
If the expression stays bounded, call them equivalent. In the second
case their coordinate changes converge, after extraction, to a
similarity on compact sets; they represent the same limit up to that
similarity. Indeed near a common limiting center the changes of
isothermal coordinates linearize to similarities. We may pass to
subsequences to obtain this dichotomy for any finite set of charts.

Choose successively nonconstant plane limits in charts orthogonal
to all those already chosen, allowing a further subsequence at each
step. For any finite such selection, on the root take a compact set
away from the atoms and all limiting centers. In each plane take a
compact set away from the atoms and the limiting positions of all
finer centers bounded in its coordinates. After extraction the physical
images of these sets are pairwise disjoint for large $j$. Indeed, for
comparable scales the centers separate in units of that scale. A
smaller set either escapes every compact set of the larger chart or
shrinks to one of the omitted points. By \eqref{prescribed} and
exhaustion of the components we obtain
\[
 E(Q_*)+\sum_{\alpha}E(Q_\alpha)\le E_\infty.
\]
Thus the selection ends after at most $E_0/\hbar_N$ additions. We
denote the resulting set of nonconstant plane vertices by $V_{\rm en}$.
Maximality here excludes an additional orthogonal nonconstant limit
even on a subsequence. In particular every sphere supplied by
Lemma~\ref{lem:atom-sphere} in a subsequent rescaling must be
equivalent, after extraction, to one of the selected charts.

We can now replace each selected chart by a packet chart. In
the coordinates of the chart let $\mathcal P$ be a strict block of
the limiting plane, pulled back from the normalization in
\eqref{block}. Its physical parameters are
\[
 z(p)=z(b_j)+e^{-\omega(z(b_j))}\sigma_j y,\qquad
 q=\sigma_j r,\qquad (y,r)\in\mathcal P .
\]
Here $dA_h(p)\,dq/q^3=(1+o(1))\,dy\,dr/r^3$ uniformly on $\mathcal P$.
The moment comparison in Section~\ref{sec:records} applies to the
full limiting measure, including the atoms, by \eqref{block}.
The resulting block therefore has $\Lambda_j$-measure bounded
below. Any member has $d_h(b_P,b_j)=O(\sigma_j)$ and
$\rho_+q\le\sigma_P\le4q$, hence gives an equivalent chart. Write
$(b_{\alpha,j},\sigma_{\alpha,j})$ for the representatives so chosen.

\subsection{The tree structure and the neck regions}

The relative positions and scales of the packet charts determine
the edges of the tree. Each edge corresponds to an annulus between
the scales of a parent and a child.

\begin{definition}\label{def:contain}
Say that $\alpha$ contains $\beta$ if
$\sigma_{\beta,j}/\sigma_{\alpha,j}\to0$ and
$d_h(b_{\alpha,j},b_{\beta,j})=O(\sigma_{\alpha,j})$.
The root $*$ contains all plane charts; set $\sigma_{*,j}=1$.
The parent of a chart is its smallest container, initially
among the selected charts and the root.
\end{definition}
Pass to a subsequence along which all relative scales have limits in
$[0,\infty]$ and all relative centers either converge or tend to
infinity in the units of the chart concerned. Containment is transitive by the
triangle inequality. Two charts containing a given chart are ordered:
if their scales were comparable they would be equivalent, and
otherwise the smaller is
contained in the larger. Thus the parent is well defined.
For a child $\beta$ of $\alpha$, denote the limiting position of its
center in $\alpha$ by $a_{\alpha\beta}$, a point of $\Sigma$ in the
root case. We call it the mark of $\beta$.

If several children share a mark, let $d_j$ be the diameter of the
set of their centers and insert a chart of radius $d_j$ centered at one of them.
Incomparability and orthogonality imply that the distance between
any two of these centers divided by the larger of their two scales
tends to infinity. Thus all their scales are $o(d_j)$, while
$d_j=o(\sigma_{\alpha,j})$. The inserted chart has at least two
distinct limiting marks. Its limit is constant: an equivalent selected
chart would have been a strictly intermediate ancestor. Repeat for
groups that still share a mark. Each repetition concerns a strictly
smaller group, and every inserted ghost has at least two children.
The number of vertices is therefore bounded in terms of $E_0$ and
the sphere gap.

At each vertex the atoms are exactly the child marks. For one direction,
a nonconstant descendant of the child contributes a positive compact
core collapsing to the mark. Conversely Lemma~\ref{lem:atom-sphere}
at an atom gives a selected descendant up to equivalence, and the first
child on the path to that descendant has the specified mark.

For each edge $e=(\alpha,\beta)$ and large integer $m$, put
\[
 N_{e,j}^m=B_{\sigma_{\alpha,j}/m}(b_{\beta,j})
        \setminus\overline B_{m\sigma_{\beta,j}}(b_{\beta,j}).
\]
The core of a vertex is its ball of radius $m\sigma_{\alpha,j}$
(all of $\Sigma$ at the root), with the outer balls of its outgoing
annuli removed. For fixed sufficiently large $m$ and then large $j$,
these holes are disjoint and contained in that core's original ball.
The cores and annuli partition $\Sigma$ up to circles. In vertex
coordinates the core boundaries converge to circles off the atoms,
so the core energies converge by \eqref{prescribed}. As $m\to\infty$
they exhaust the component energies. Taking a diagonal subsequence
for integer $m$ and using monotonicity of the annuli in $m$ gives
\begin{equation}\label{eq:partition}
 E_\infty= E(Q_*)+\sum_{\alpha\in V_{\rm en}}E(Q_\alpha)
       +\sum_e\lim_{m\to\infty}\lim_{j\to\infty}
                      E(f(t_j);N_{e,j}^m).
\end{equation}
By the iterated limit we mean $j\to\infty$ first and then
$m\to\infty$, as in \eqref{eq:partition}.

\begin{lemma}\label{lem:deep-interior}
Let $e=(\alpha,\beta)$ be an edge and suppose
$\sigma_{\beta,j}\ll d_j\ll\sigma_{\alpha,j}$, where
$u_j\ll v_j$ means $u_j/v_j\to0$. In the chart based at $b_{\beta,j}$
of length $d_j$, every subsequential energy measure limit has the form
\begin{equation}\label{eq:deep}
 M\delta_0,\qquad M\ge\hbar_N.
\end{equation}
There is a constant $C$ such that for large $j$ every active packet
$P=(p,q)$ at $t_j$ satisfies
\begin{equation}\label{eq:split}
 q+d_h(b_{\beta,j},b_P)\le C\sigma_{\beta,j}
 \quad\text{or}\quad
 q+d_h(b_{\beta,j},b_P)\ge C^{-1}\sigma_{\alpha,j}.
\end{equation}
\end{lemma}

\begin{proof}
The intermediate chart is orthogonal to every selected chart. The
ancestors of $\beta$ have scales much larger than $d_j$, and $\beta$
and its descendants have much smaller scales. In a different branch,
the centers separate at the scale of the common ancestor, by distinctness
of its child marks. Thus the limit is constant. An atom away from zero
would give, by Lemma~\ref{lem:atom-sphere}, a nonconstant chart with
scale $o(d_j)$ and center at distance comparable to $d_j$ from
$b_{\beta,j}$. This is orthogonal even to the subtree at $\beta$,
whose centers lie within $O(\sigma_{\beta,j})$ of $b_{\beta,j}$,
contradicting maximality. The subtree itself contributes positive
mass at zero, giving \eqref{eq:deep}.

If \eqref{eq:split} fails, take a subsequence and active packets for
which $d_j=q_j+d_h(b_{\beta,j},b_{P_j})$ is intermediate. If
$q_j/d_j\to0$, their supports are contained in the annulus of rescaled
radii $1/2$ and $2$, contradicting $M(P_j)>m_0$ by \eqref{eq:deep}.
Otherwise take a subsequence with $q_j/d_j\ge c>0$. The supports are
then contained in a fixed rescaled ball. Evaluate the variance at
$b_{\beta,j}$ if it belongs to $\overline B_{2q_j}(p_j)$; if not,
choose the nearest point of that ball to $b_{\beta,j}$. For each
point $y$ in the support the distance to this competitor is at most
$2d_h(y,b_{\beta,j})$. Thus
\[
 \rho_{P_j}^2\le
 \frac{4}{m_0 q_j^2}\int_{B_{6d_j}(b_{\beta,j})}
             d_h(y,b_{\beta,j})^2\,d\mu_{f(t_j)}(y)=o(1)
\]
by \eqref{eq:deep}, contradicting $\rho_{P_j}>\rho_-$.
\end{proof}

In particular every fixed-width logarithmic strip deep in an edge
has vanishing energy, uniformly as $m\to\infty$ after $\limsup_j$.
Otherwise its middle radius gives a sequence $d_j$ in
\eqref{eq:deep} with positive mass in a fixed compact annulus.
The same holds on fixed enlargements of these strips or with centers
shifted by $O(\sigma_{\beta,j})$. This assertion concerns individual
strips; \eqref{eq:partition} still requires an estimate for their sum.

In fact the image of each such strip has vanishing diameter, by the
local uniform convergence in \eqref{prescribed} on a rescaled
annulus away from zero. This does not bound the diameter of the union
of a growing number of strips.

\section{The energy identity}\label{stress}

We first estimate the energy on all the edges of a tree at the same
times. The argument applies to every sequence $t_j\to\infty$ for which
\begin{equation}\label{rate}
 L_j^2D_j\longrightarrow0,\qquad
 L_j=L(t_j),\quad D_j=\D(t_j).
\end{equation}
There is a single measurable set $\mathcal B$ with
\[
 \int_{\mathcal B}\frac{dt}{t}<\infty,\qquad
 \int_{\mathcal B}\frac{dt}{L(t)^2}<\infty
\]
such that \eqref{rate} holds along every sequence outside $\mathcal B$.
To see this, take $T_1=1$, $T_k\uparrow\infty$ with
$\int_{T_k}^\infty\D\le 2^{-2k}$ for $k\ge2$, and put $g(t)=2^k$ on
$[T_k,T_{k+1})$. The depth is measurable by monotonicity of the mass
in the trial radius. On $\mathcal B=\{t\ge1:g(t)L(t)^2\D(t)>1\}$,
the second integral is bounded by $\int_1^\infty g\D<\infty$.
The first follows from Proposition~\ref{prop:depth}.

\subsection{Vanishing of the neck energy along selected sequences}

Fix a sequence satisfying \eqref{rate} and extract a tree as in
Section~\ref{tree}. On each neck the tension estimate will control
the angular energy. To bound the radial energy as well, we need a
center about which the local dilations in \eqref{law} detect the
difference of the two energies.

Fix an edge $e=(\alpha,\beta)$. Choose a nonconstant vertex in the
subtree at $\beta$, possibly $\beta$ itself. By the construction
in Section~\ref{tree} it gives a strict block $\mathcal P_j$ at
its own scale. Its center is at distance $O(\sigma_{\beta,j})$
from $b_{\beta,j}$ by transitivity. Thus
\[
 \Lambda_j(\mathcal P_j)\ge c>0,\qquad
 \lambda(t_j)\le q\le q+d_h(b_P,b_{\beta,j})\le C\sigma_{\beta,j}
                 \quad(P\in\mathcal P_j).
\]
The first inequality for $q$ follows from $M(P)>m_0>m_{\rm c}$ in the
definition of $\lambda$. In particular,
\begin{equation}\label{eq:edge-length}
 \log(\sigma_{\alpha,j}/\sigma_{\beta,j})\le L_j+C .
\end{equation}
Cauchy--Schwarz with the measure $d\Theta$ gives
\begin{align*}
 \int_{\mathcal P_j}\int_q^{r_*}|P_f(b_P,r)|\frac{dr}{r}\,d\Lambda_j
 &\le (D_j/\xi)^{1/2}
 \left(\int_{\mathcal P_j}(1+\log(r_*/q))\log(r_*/q)\,d\Lambda_j\right)^{1/2}\\
 &\le (C_W/\xi)^{1/2}L_j\sqrt{D_j}.
\end{align*}
Thus some packet $P_j=(p_j,q_j)$ in the block, with center
$b=b_{P_j}$, satisfies
\begin{equation}\label{stress-small}
 \int_{q_j}^{r_*}|P_f(b,r)|\frac{dr}{r}
 \le C L_j\sqrt{D_j}=o(1).
\end{equation}
The packets may differ from one edge to the next, but the times
$t_j$ are the same for the entire tree.

\paragraph{The tension on the neck.}
We shall need the estimate both at the center $b$ just chosen and
at the center $b_{\beta,j}$ of the child in Section~\ref{sec:geodesic}.
In an isothermal coordinate about the limiting
position of the centers, take a center $b'$ with
$d_h(b',b_{\beta,j})=O(\sigma_{\beta,j})$. Write
$R=|z-z(b')|$ and, for a large fixed integer $m$, put
\[
 R_-=m\sigma_{\beta,j},\qquad R_+=\sigma_{\alpha,j}/m,\qquad
 s=\log(R/R_-),\qquad n=\log(R_+/R_-).
\]
On $0\le s\le n$ set $d(s)=\min(s,n-s)$. Write $v(s,\theta)$
for $f(t_j)$ in these coordinates and $\tau_0$ for the projection of
$v_{ss}+v_{\theta\theta}$ to $T_vN$. We have $n\to\infty$ since
$\sigma_{\beta,j}/\sigma_{\alpha,j}\to0$, and $n^2D_j\to0$ by
\eqref{eq:edge-length} and \eqref{rate}.

For $m$ sufficiently large, Lemma~\ref{lem:deep-interior} and
\eqref{kernel} imply
\begin{equation}\label{eq:cylinder-weight}
 R^2 e^{2\omega} w_f
 \le C\left(\frac1{1+s}+e^{-2(n-s)}\right)
 \le \frac{C}{1+d(s)}.
\end{equation}
Indeed, in the first alternative of \eqref{eq:split}, $q\le C\sigma_{\beta,j}$
and the distance to $b_P$ is comparable to $R$. Thus the logarithmic
denominator is at least $c(1+s)$. In the other alternative,
$q+d_h(x,b_P)\ge c\sigma_{\alpha,j}$ by the triangle inequality
and $R\le R_+$. Its contribution after multiplication by $R^2$
is bounded by $C(R/\sigma_{\alpha,j})^2$, as is the background term.
Use \eqref{weight} to sum both estimates. All constants can be taken
independent of $m$ once $m$ is large enough, and the estimates hold
on fixed enlargements with the distances to the ends adjusted.

Since $\tau_0=R^2e^{2\omega}\tau_h$ and
$dA_h=R^2e^{2\omega}ds\,d\theta$, we obtain from \eqref{eq:cylinder-weight}
\begin{equation}\label{eq:weighted-tension}
 \int_0^n\int_{S^1}(1+d(s))|\tau_0|^2\dd\theta\dd s
 \le C D_j=o(n^{-2}).
\end{equation}
This is where the addition of the metrics in \eqref{eq:metric} and
the logarithmic denominator enter the analysis of the connecting curves.

\paragraph{Angular energy.}
We first work with any of the centers $b'$ allowed above. All
estimates are valid for sufficiently large fixed $m$ and then large
$j$, and on cylinders enlarged by a fixed width.

\begin{lemma}\label{lem:angular}
We have $\sup_s\int_{S^1}|dv(s,\theta)|^2\dd\theta\le C$. Moreover,
for some $\delta>0$ and all $3\le a\le n/2$,
\begin{equation}\label{eq:tangential}
 \int_{\{d\ge a\}\times S^1}(1+d)
       \left(|v_\theta|^2+|\nabla v_\theta|^2\right)
            \le C(D_j+e^{-\delta a}).
\end{equation}
All derivatives in this estimate are Euclidean.
\end{lemma}
\begin{proof}
By Lemma~\ref{lem:deep-interior} the supremum of the energy over
all strips of width four tends to zero as $m\to\infty$ after
$\limsup_j$. Covering a unit strip $U$ by a bounded number of small
disks, the interior estimate \cite[Lemma~2.1]{WWZ} together with
\eqref{eq:weighted-tension} gives the same conclusion for
$\|dv\|_{W^{1,2}(U)}$, hence for $\|dv\|_{L^4(U)}$. The trace
estimate gives the first assertion.

Choose $A$ large and $\delta$ small. Put
$w_a(s)=(A+d(s))\exp[-\delta(a-d(s))_+]$ and
$W=\zeta^2 w_a$, with $\zeta=1$ on $d\ge2$, zero on $d\le1$,
$|\zeta'|\le C$. Integration by parts in both variables gives
\[
 \int W|\nabla v_\theta|^2
   =\int W\Delta v\cdot v_{\theta\theta}
      -\int W'v_{s\theta}\cdot v_\theta .
\]
Here $|(\log w_a)'|\le A^{-1}+\delta$ almost everywhere.
Since $v_\theta$ has zero mean on each circle,
$\int W|v_\theta|^2\le\int W|v_{\theta\theta}|^2$.
The last term is therefore at most
$\tfrac14\int W|\nabla v_\theta|^2+C E_0 e^{-\delta a}$
in absolute value: apply Young's inequality to the term containing
$\zeta'$ and use $w_a\le C_A e^{-\delta a}$ on its support.
The tension part of the first term is bounded by
$\tfrac14\int W|\nabla v_\theta|^2+C_A D_j$ by
\eqref{eq:weighted-tension}. For the other part the normal component
of $v_{\theta\theta}$ is $\mathrm{II}_v(v_\theta,v_\theta)$.
Its contribution is bounded by
\[
 C\int |dv|^2|\sqrt W v_\theta|^2
 \le C\sup_{U}\|dv\|_{L^4(U)}^2
          \int\big(|\nabla(\sqrt W v_\theta)|^2+W|v_\theta|^2\big),
\]
by the two-dimensional Sobolev inequality on a cover by unit strips
$U$ of bounded overlap. The last integral is bounded by
$C\int W|\nabla v_\theta|^2+C_A E_0e^{-\delta a}$ by the same
derivative and Poincar\'e bounds. Taking $m$ sufficiently large
absorbs the first term. Since $w_a=A+d$ on $d\ge a$, this gives
\eqref{eq:tangential}.
\end{proof}

Take $b'=b$ from \eqref{stress-small}. For each fixed $a$, the two
end strips of width $a$ have vanishing energy as $m\to\infty$
after $\limsup_j$. On the remaining strip the limsup of the angular
energy is at most $Ce^{-\delta a}$ by \eqref{eq:tangential}.
Letting $a\to\infty$ proves
\[
 \lim_{m\to\infty}\limsup_j
 \int_0^n\int_{S^1}|v_\theta|^2\dd\theta\dd s=0 .
\]
The same holds on each fixed enlargement.

\paragraph{Radial energy.}
Put $R_h=d_h(x,b)$, to distinguish it from the coordinate radius $R$,
and write $k(u)=-u\chi'(u)\ge0$. Since $T_f$ is trace free and
$\nabla^2(R_h^2/2)=h+O(R_h^2)$, we obtain
\[
 P_f(b,r)=
 \int k(R_h/r)\big(e-|df(e_\theta)|^2\big)\vol
       +O(r^2 E_0),
\]
where $e_\theta$ is a unit tangent to the geodesic circle.
For $a_1=m\sigma_{\beta,j}$ and $a_2=\sigma_{\alpha,j}/m$,
one has $q_j<a_1<a_2<r_*$ for large fixed $m$, then large $j$.
The right-hand side of the exact identity
\[
 \int_{a_1}^{a_2}k(R_h/r)\frac{dr}{r}
 =\chi(R_h/a_2)-\chi(R_h/a_1)
\]
lies in $[0,1]$ and equals one for $2a_1\le R_h\le a_2$.
Fubini and \eqref{stress-small} give the estimate needed on this edge:
\begin{equation}\label{edge-bound}
 E(f;\{2a_1<R_h<a_2\})
 \le C L_j\sqrt{D_j}
 +\int_{\{a_1<R_h<2a_2\}}|df(e_\theta)|^2\vol
 + C a_2^2 E_0.
\end{equation}
In a fixed isothermal subchart the distance to $b$ is
$e^{\omega(z(b))}|z-z(b)|(1+O(R_h))$, and the unit radial directions
differ by $O(R_h)$ in the background metric. Thus the angular term of \eqref{edge-bound} is
bounded by $C\int |v_\theta|^2$ on a cylinder enlarged by a fixed
width, plus $C a_2^2 E_0$. It vanishes by the angular estimate.
The shift of center is $O(\sigma_{\beta,j})$, so the annuli on the
left are cofinal with $N_{e,j}^m$ (increase $m$ by a fixed factor
in either direction). This proves the energy identity on the selected
sequence by \eqref{eq:partition}.

\subsection{Passage to arbitrary sequences of times}\label{sec:all}

For a maximal tree $\mathcal T$ extracted at times $t_j\to\infty$ write
\[
 H(\mathcal T)=E(Q_*)+\sum_{\alpha\in V_{\rm en}}E(Q_\alpha).
\]
We have proved $H(\mathcal T)=E_\infty$ on the sequences considered
above. For an arbitrary sequence we know only that each fixed-width
strip deep in a neck has vanishing energy, while the number of strips
need not be bounded. We therefore show instead that $H(\mathcal T)$ cannot
vary from one sequence to another.

Choose $\zeta\in C_c^\infty((1,2))$ with $0\le\zeta\le1$ and
$\zeta(3/2)=1$. For $0<2\eta<\hbar_N$ put
\[
 D_\eta(f,x)=\max_{0\le q\le r_*/2}
   \zeta\big(M_f(x,q)/\eta\big)\Gamma_2\big(\rho_f(x,q)\big),
 \qquad H_\eta(t)=\int_\Sigma D_\eta(f(t),x)\,d\mu_t(x).
\]
This test uses the packet moments but does not change the cutoffs in
the equation. Set the product equal to zero at zero mass or radius.
On every compact interval of positive times, $\sup_{t,x}M_{f(t)}(x,q)
=O(q^2)$. Thus the product is continuous in $(t,x,q)$, including at
$q=0$, and $H_\eta$ is continuous in time.

\begin{lemma}[Uniform approximation of the component energies]
\label{lem:component-test}
There is a function $\omega(\eta)\to0$ as $\eta\downarrow0$, independent
of the sequence and the tree, such that
\begin{equation}\label{eq:sandwich}
 H(\mathcal T)-\omega(\eta)
 \le\liminf_{j\to\infty} H_\eta(t_j)
 \le\limsup_{j\to\infty} H_\eta(t_j)\le H(\mathcal T).
\end{equation}
\end{lemma}

\begin{proof}
Fix $\eta$. For each edge $e=(\alpha,\beta)$ the test
$D_\eta(f(t_j),\cdot)$ vanishes on
$N_{e,j}^m$ for all sufficiently large fixed $m$ and then all large $j$.
Otherwise, by a diagonal choice, there would be points $x_j$ and
radii $q_j$ at which the product is positive and
\[
 \sigma_{\beta,j}\ll d_j:=d_h(x_j,b_{\beta,j})\ll\sigma_{\alpha,j}.
\]
At scale $d_j$ about $b_{\beta,j}$ the limiting measure is $M\delta_0$
with $M\ge\hbar_N$, by \eqref{eq:deep}, and the rescaled centers $x_j$
approach the unit circle. If $q_j/d_j\to0$ the packet mass tends to
zero; if $q_j/d_j\to\infty$ its lower limit is at least $\hbar_N$.
Both contradict $\eta<M_{f(t_j)}(x_j,q_j)<2\eta$. For a finite positive
limiting ratio the cutoff measures have bounded rescaled support.
Their masses are bounded below, so after normalization they converge
to $\delta_0$ and $\rho_f(x_j,q_j)\to0$, again a contradiction.
The upper bound follows by integrating over the remaining cores,
where $D_\eta\le1$, and letting $m\to\infty$.

For the lower bound, define $D_\eta^Q$ on each component $Q$ by
taking the same supremum over radii $q>0$ for which the closed ball of radius $2q$
misses the child marks. Keep $q<r_*/2$ on the root, but allow every
such Euclidean radius on a plane. These tests are measurable since
one may use rational radii. For each admissible ball of positive mass,
the packet moments converge by \eqref{prescribed} and smooth convergence
of the rescaled metrics. A fixed radius on a plane corresponds to a
physical radius tending to zero. Hence the lower limit of the tests
in each chart is at least $D_\eta^Q$. The energy densities converge
in $L^1$ on disjoint compact cores. Fatou's lemma and exhaustion give
\[
 \liminf_j H_\eta(t_j)\ \ge\ \sum_Q\int D_\eta^Q\,d\mu_Q .
\]

It remains to show that $\sum_Q\int(1-D_\eta^Q)\,d\mu_Q$ tends to
zero uniformly over the trees. Suppose this sum is bounded
below by $\varepsilon>0$ along a sequence $\eta_k\downarrow0$ and
trees $\mathcal T_k$. The energy gap and the branching condition
bound the numbers of components and marks. Pass to a fixed tree type.
At each vertex the component maps are themselves harmonic, so
Parker's theorem \cite[Theorem~2.2]{Parker} applies to this sequence.
We do not apply it to the original time slices.
On a plane we may first dilate the map, carrying the marks with it,
so that the energy outside $B_1$ is less than $\hbar_N/3$. This
preserves the test integral and excludes concentration at infinity
on the compactified sphere.

By the energy identity for these harmonic maps we can cover all but
$\varepsilon/2$ of their total energy, for large $k$, by finitely
many disjoint compact cores in the new charts. We choose the cores
away from concentration points and limiting positions of the old
marks, and where the limiting derivatives are bounded away from zero.
This is possible since the excluded points and the zero sets of the
derivatives carry no limiting component energy. On neighborhoods of
the cores, convergence is smooth by interior regularity for harmonic
maps. In units of the new chart scale the metrics converge smoothly
and the energy densities are equicontinuous and bounded above and
below by positive constants.

Thus at every point of these cores, radii $c\sqrt{\eta_k}$ and
$C\sqrt{\eta_k}$ in chart units bracket the mass $3\eta_k/2$.
An intermediate radius realizes this mass and, in the original
component, is admissible for large $k$. In normal coordinates scaled
by this radius, the normalized cutoff measures converge uniformly
in the choice of center to the probability measure proportional to
$\chi(|y|)\,dy$. Its barycenter is zero, so
\[
 \rho^2\longrightarrow
 \frac{\int_{\R^2}|y|^2\chi(|y|)\,dy}
      {\int_{\R^2}\chi(|y|)\,dy}\ \ge\ \tfrac18>\rho_+^2.
\]
Consequently $D_{\eta_k}^Q=1$ on the cores, contradicting the
assumed loss. This proves \eqref{eq:sandwich}.
\end{proof}

\begin{lemma}[Critical values of the component energy]
\label{lem:component-values}
The sums in $[0,E_0]$ of the energies of a harmonic map from
$(\Sigma,h)$ and finitely many harmonic spheres form a closed set
$S$ of Lebesgue measure zero.
\end{lemma}

\begin{proof}
Omit constant spheres. The energy gap bounds the number of remaining
spheres. Given a convergent sequence of sums, pass to a fixed number
of summands and apply \cite[Theorem~2.2]{Parker} to each. The energies
of all additional bubbles are allowed in the limiting sum, proving
closedness.

For fixed $k$ consider the sum of the energies on
$H^3(\Sigma,N)\times H^3(\sph,N)^k$. At a harmonic tuple the
linearization of the tension section, with $H^1$ fibers, is elliptic
Fredholm. In a local trivialization project the section onto the
range of this linearization. The derivative on a closed complement
of its kernel is an isomorphism onto the range. By the implicit
function theorem the zero set of the projected section is locally
a smooth graph over the finite-dimensional kernel. Every nearby
harmonic tuple lies on this graph and is a critical point of the
energy restricted to it. Sard's theorem gives a null set of values.
Second countability gives a countable cover by such neighborhoods;
we then take the union over $k$.
\end{proof}

\begin{proof}[Proof of Theorem~\ref{thm:energy}]
Suppose two trees give sums $H_1<H_2$. By
Lemma~\ref{lem:component-values} choose $c\in(H_1,H_2)\setminus S$
and fix $\eta$ so that $\omega(\eta)<\dist(c,S)$. By
Lemma~\ref{lem:component-test}, $H_\eta$ takes values on both sides
of $c$ arbitrarily far out in time. Continuity gives $s_j\to\infty$
with $H_\eta(s_j)=c$. Extracting a maximal tree there and using
\eqref{eq:sandwich} gives $\dist(c,S)\le\omega(\eta)$, a contradiction.
The common sum is $E_\infty$ by the energy identity already proved
on the selected sequences. Since the neck energies in
\eqref{eq:partition} are nonnegative, each vanishes in the iterated
limit.
\end{proof}

\section{Geodesic necks}\label{sec:geodesic}

Vanishing neck energy does not force the two attaching values to
coincide. Indeed, let $c:[0,1]\to N$ be any constant speed curve.
On $[0,n]\times S^1$ the map $v(s,\theta)=c(s/n)$ has energy
$\pi\operatorname{Length}(c)^2/n$. As $n\to\infty$ the energy tends
to zero while the image remains the same.

We now return to sequences satisfying \eqref{rate}. Along these
sequences the rate of decay of the energy on the trimmed neck
determines the length of the connecting curve. The estimates
\eqref{eq:weighted-tension} and \eqref{eq:tangential} also control
its covariant acceleration, allowing us to identify the limit as
a geodesic.

Fix an edge $e=(\alpha,\beta)$. On the cylinder of
Section~\ref{stress} take $b'=b_{\beta,j}$ and
fix $m$ sufficiently large for Lemma~\ref{lem:angular} to apply.
Write $n=n_j$ and $d(s)=\min\{s,n-s\}$. As $s$ increases, we go
from the child to the parent; the corresponding attaching values are
\[
             c_-=Q_\beta(\infty),\qquad
             c_+=Q_\alpha(a_{\alpha\beta}).
\]

To compare \eqref{eq:weighted-tension} with the hypothesis on the
tension in \cite[Theorem~1.3]{Rup}, equip this cylinder with the
hyperbolic collar metric $\hat g=\hat\rho^2(ds^2+d\theta^2)$ whose core
geodesic has length $\hat\ell$, where
\[
 \hat\rho(s)=\frac{\hat\ell}{2\pi\cos(\hat\ell(s-n/2)/(2\pi))},\qquad
 n=\frac{4\pi}{\hat\ell}\left(\frac{\pi}{2}
                  -\arctan(\sinh(\hat\ell/2))\right).
\]
Thus $\hat\ell\asymp n^{-1}$ and $\hat\rho^{-1}\le C(1+d)$, by the
formula at an endpoint and the derivative bound $|(\hat\rho^{-1})'|\le1$.
Consequently
\[
 \hat\ell^{-1}\|\tau_{\hat g}(v)\|_{L^2(\hat g)}^2
 =\hat\ell^{-1}\int \hat\rho^{-2}|\tau_0|^2
 \le C n^2D_j\longrightarrow0.
\]
This comparison takes place on the annulus alone; the conformal
class of $\Sigma$ stays fixed. We shall use the circle averages
of \cite{HRT,Rup} and prove the convergence directly. Keeping the
original logarithmic coordinate will also give the length of the
limiting curve.

In the ambient Euclidean space put
\[
 \bar v(s)=\frac1{2\pi}\int_{S^1}v(s,\theta)\dd\theta,\qquad
 c(s)=\pi_N(\bar v(s)),\qquad \Omega(s)=\osc_{\{s\}\times S^1}v ,
\]
where $\pi_N$ is nearest point projection. The small energy on
each strip and the interior $W^{2,2}$ estimate make $\Omega(s)$ uniformly
small for large $m$ and then large $j$. Thus $c$ is well defined
and $\sup_\theta|v(s,\theta)-c(s)|\le 2\Omega(s)$.

\begin{proposition}\label{prop:length}
For $K$ sufficiently large and fixed let
\[
 b=K\log n,\qquad I=[b,n-b],\qquad
 \mathcal E_j=E(v;I\times S^1).
\]
After passage to a subsequence there are intervals $J_j\subset I$
such that, writing $\ell_j=\operatorname{Length}(c|_{J_j})$, we have
\begin{equation}\label{eq:length}
 \ell_j=\sqrt{n\mathcal E_j/\pi}+o(1).
\end{equation}
The curves $c|_{J_j}$ satisfy the alternatives of
Theorem~\ref{thm:geo}. The two parts of the cylinder outside $J_j$
have images tending to $c_-$ and $c_+$, respectively, after strips
of width $\Lambda$ are removed at $0$ and $n$ and the limits are
taken first as $j\to\infty$ and then as $\Lambda\to\infty$.

If $\ell_j\to\ell<\infty$, then on $[0,1]\times S^1$,
\[
 v\big(b+(n-2b)x,\theta\big)\longrightarrow G(x)
 \qquad\text{uniformly and strongly in }H^1 .
\]
Here $G$ is the limiting geodesic from $c_-$ to $c_+$ with
constant speed $\ell$, or the constant map $c_-=c_+$ if $\ell=0$.
\end{proposition}

\begin{proof}
For fixed $m$ a tail of a neighboring component may still contribute
a positive amount of energy as $j\to\infty$. The
trimming in \eqref{eq:length} removes this contribution before
multiplication by $n$.

To estimate the covariant acceleration of $c$, let $P_c$ denote
the orthogonal projection onto $T_cN$.
Using the trace bound in Lemma~\ref{lem:angular}, we obtain
\begin{align*}
 |c'-\bar v'|&\le C\Omega(s),\\
 |\nabla_s c'|&\le C\Omega(s)+C\left(\int_{S^1}|\tau_0|^2\dd\theta\right)^{1/2}.
\end{align*}
In fact, averaging $D\pi_N(v)v_s=v_s$ and comparing with
$c'=D\pi_N(\bar v)\bar v'$ gives the first inequality. For the
second, differentiate once more and project:
\[
 \nabla_s c'=P_cD^2\pi_N(\bar v)[\bar v',\bar v']
                 +P_cD\pi_N(\bar v)\bar v'' .
\]
Replacing $(\bar v,\bar v')$ by $(c,c')$ in the first term costs
at most $C\Omega(s)$, and $D^2\pi_N(c)[c',c']$ is normal to $N$.
In the second term use
$\bar v''=\overline{\tau_0}+\overline{\mathrm{II}_v(dv,dv)}$.
Since $D\pi_N(v)$ annihilates the normal space at $v$, the contribution
of the second fundamental form is bounded by
$C\Omega(s)\int_{S^1}|dv|^2\dd\theta\le C\Omega(s)$.

Now $\Omega(s)^2\le C\int_{S^1}|v_\theta|^2\dd\theta$ and
$\int_{S^1}|v_s-\bar v'|^2\dd\theta\le\int_{S^1}|v_{s\theta}|^2\dd\theta$.
Hence \eqref{eq:weighted-tension} and \eqref{eq:tangential} give,
for $3\le a\le n/2$,
\begin{equation}\label{eq:acceleration}
 \int_{d\ge a}(1+d)
 \left[|\nabla_s c'|^2+
       \int_{S^1}\!\big(|v_s-c'|^2+|v_\theta|^2\big)\dd\theta\right]\dd s
 \le C(D_j+e^{-\delta a}).
\end{equation}

To compare the length of $c$ on $I$ with the energy $\mathcal E_j$,
choose $K$ so that $\delta K>4$. At $a=b$ the right-hand side
of \eqref{eq:acceleration} is $\varepsilon_j^2/n^2$ with
$\varepsilon_j\to0$, since $n^2D_j\to0$. Set $p(s)=|c'(s)|$
and $A_j=np(n/2)$. Integrating $|p'|\le|\nabla_s c'|$ between
$s\in I$ and the midpoint and using Cauchy--Schwarz yields
\begin{equation}\label{eq:speed}
 |p(s)-A_j/n|\le\frac{\varepsilon_j}{n}
 \left(\log\frac{1+n/2}{1+d(s)}\right)^{1/2}.
\end{equation}
The logarithm has integral at most $Cn$. Thus
$\|p-A_j/n\|_{L^2(I)}\le C\varepsilon_j/\sqrt n$.
Jensen's inequality and boundedness of $D\pi_N$ give
$\int_I p^2\le CE_0$, so $A_j\le C\sqrt n$.

The $L^2$ triangle inequality applied to $(v_s,v_\theta)$ and
$(c',0)$ in \eqref{eq:acceleration} gives
\[
 \left|\sqrt{\mathcal E_j}-\sqrt{\pi}\,\|p\|_{L^2(I)}\right|
      \le C\varepsilon_j/n .
\]
Replacing $p$ by $A_j/n$ in the $L^1$ and $L^2$ norms costs
$o(1)$ and $o(n^{-1/2})$, respectively. Since
$A_j b/n=O((\log n)/\sqrt n)$, it follows that
\begin{equation}\label{eq:midlength}
 \int_I p\dd s=A_j+o(1),\qquad
         \sqrt{n\mathcal E_j/\pi}=A_j+o(1).
\end{equation}

We next identify the limits of $c(b)$ and $c(n-b)$.
For $\Lambda\ge4$ and $\Lambda\le s\le b$, integrate $|p'|$
between $s$ and $b$ on successive unit intervals. On the interval
starting at $k$ the bound in \eqref{eq:acceleration} gives at most
$C(\sqrt{D_j}+e^{-\delta k/2})$. Hence
\[
 \int_\Lambda^b p\dd s\le b p(b)
          +Cb^2\sqrt{D_j}+C e^{-\delta\Lambda/2}.
\]
The first two terms vanish by \eqref{eq:speed} and \eqref{rate}.
The corresponding bound holds at the other end.
By the one-dimensional trace inequality in $s$ for $v_\theta$
and \eqref{eq:tangential} with $a=\Lambda-1$,
\[
 \sup_{d\ge\Lambda}\Omega(s)^2\le C(D_j+e^{-\delta\Lambda}).
\]
Thus, as $j\to\infty$ and then $\Lambda\to\infty$, the maps on
$[\Lambda,b]\times S^1$
and $[n-b,n-\Lambda]\times S^1$ each have vanishing oscillation.

For fixed $\Lambda$ the inner circle $s=\Lambda$ has radius
$m e^\Lambda\sigma_{\beta,j}$, so it converges in the child chart
to a circle of radius a fixed multiple of $me^\Lambda$.
The outer circle $s=n-\Lambda$ similarly has radius a fixed
multiple of $e^{-\Lambda}/m$ about the child mark in the parent
chart, with the same interpretation in local coordinates on the root.
The circles avoid all marks for $m$ large. Proposition~\ref{prop:chartlimits}
gives uniform convergence on neighborhoods of these circles. Letting
$\Lambda\to\infty$ gives precisely $c_-$ and $c_+$, by smoothness
of the components including at infinity. The preceding bounds imply
$c(b)\to c_-$ and $c(n-b)\to c_+$.

Pass to a subsequence so that $A_j$ has a limit in $[0,\infty]$.
If the limit is zero, take $J_j=I$. By \eqref{eq:midlength} the
curve collapses and its two end values agree. Otherwise $A_j\ge c_0>0$.
Set
\[
 \eta_j=\max\{\varepsilon_j,n^{-1/4}\},\qquad
 h_j=\frac{n\eta_j}{A_j},\qquad J_j=[h_j,n-h_j].
\]
Since $A_j\le C\sqrt n$, we have $b<h_j=o(n)$ for large $j$.
By the $L^1$ estimate for $p-A_j/n$, the length lost in going
from $I$ to $J_j$ is at most $2\eta_j+o(1)$. This proves
\eqref{eq:length} and the asserted end behavior. Also
\[
 \sup_{J_j}\left|\frac{np(s)}{A_j}-1\right|
 \le C\frac{\varepsilon_j}{A_j}
        \sqrt{\log(2A_j/\eta_j)}=o(1),
\]
since $\eta_j/A_j\to0$ and $\varepsilon_j\le\eta_j$.
In particular the speed is positive on $J_j$.

Let $\gamma_j$ be the reparametrization by arclength $u$, with
length $\ell_j$. The curvature is the part of $\nabla_s c'$ normal
to the velocity in $TN$, divided by $p^2$. Thus
\[
 \int_0^{\ell_j}|\nabla_u\dot\gamma_j|^2\dd u
 \le\int_{J_j}\frac{|\nabla_s c'|^2}{p^3}\dd s
 \le C\frac{n^3}{A_j^3}\frac{\varepsilon_j^2}{n^2h_j}
 =C\frac{\varepsilon_j^2}{A_j^2\eta_j}\longrightarrow0 .
\]
Even when $\ell_j\to\infty$ we have, since $\ell_j\sim A_j$,
\[
 \|\nabla_u\dot\gamma_j\|_{L^1(0,\ell_j)}
 \le\ell_j^{1/2}\|\nabla_u\dot\gamma_j\|_{L^2(0,\ell_j)}
 \le C\frac{\varepsilon_j}{\sqrt{A_j\eta_j}}\longrightarrow0.
\]
For $\ell_j\to\ell\in(0,\infty)$ pull the curves back to
$[0,\ell]$ by the affine identifications. For $\ell_j\to\infty$
use compact intervals starting at either end, reversing direction
at the far end. In either case the speeds tend uniformly to one.
The extrinsic second derivative is the sum of the covariant
acceleration and $\mathrm{II}(\dot\gamma_j,\dot\gamma_j)$ in the
chosen parameter. The resulting $W^{2,2}$ bound gives compactness
in $C^1$. The second fundamental form term then converges uniformly
and the acceleration tends to zero in $L^2$, proving strong
$W^{2,2}$ convergence to a unit speed geodesic. We take a diagonal
subsequence over the compact intervals and the finitely many edges.

It remains to prove convergence of the maps on the rescaled
cylinder when $\ell_j\to\ell<\infty$. Put $M_j=n-2b$, $s_j(x)=b+M_jx$,
$C_j(x)=c(s_j(x))$ and $V_j(x,\theta)=v(s_j(x),\theta)$.
By the $L^2$ estimate after \eqref{eq:speed} and by \eqref{eq:midlength},
\[
 \big\||C_j'|-\ell\big\|_{L^2(0,1)}
 \le \sqrt{M_j}\,\|p-A_j/n\|_{L^2(I)}
                +|M_jA_j/n-\ell|\longrightarrow0 .
\]
Consequently $\int_0^x|C_j'(y)|\dd y\to\ell x$ uniformly. When
$\ell>0$, replacing $s_j(x)$ by its nearest point in $J_j$
changes $C_j(x)$ by at most the length discarded from $I$, which
is $o(1)$. Its arclength coordinate measured from the left end
of $J_j$ differs from $\int_0^x|C_j'|\dd y$ by at most the same
amount. The uniform convergence of the arclength curves therefore
gives $C_j\to G$ uniformly. For $\ell=0$ this follows from the
length bound and $c(b)\to c_-$. In both cases $C_j\rightharpoonup G$
in $H^1$, and $\|C_j'\|_2\to\ell=\|G'\|_2$, so the convergence is strong.

Finally $\|V_j-C_j\|_\infty\le 2\sup_{d\ge b}\Omega(s)\to0$.
Extending $C_j$ constantly in $\theta$, we have by
\eqref{eq:acceleration}
\[
 \|\partial_x(V_j-C_j)\|_2^2+\|\partial_\theta V_j\|_2^2
 \le (M_j+M_j^{-1})\varepsilon_j^2/n^2\longrightarrow0.
\]
This proves the assertion for the entire trimmed cylinder.
\end{proof}

Every sequence $t_j\to\infty$ outside $\mathcal B$ satisfies
\eqref{rate}. Together with Theorem~\ref{thm:energy},
Proposition~\ref{prop:length} therefore proves Theorem~\ref{thm:geo}.

\section{Necks of positive diameter}
\label{sec:warped}

Inspired by Topping's example \cite{Topping}, we construct an open set
of initial maps for which the ordinary heat flow becomes singular in
finite time, whereas \eqref{flow} produces a neck of limiting diameter
at least $\pi/2$. The bound follows from the energy and the degrees
of two projections and holds even at the prescribed times of
Theorem~\ref{thm:energy}. For a family of symmetric initial maps we
obtain equality on two distinct edges along the subsequences of
Theorem~\ref{thm:geo}.

\subsection{A lower bound for an open set of initial maps}

Let $p_\pm=(0,0,\pm1)$ and $p_0=(1,0,0)$. The domain is the unit
round sphere. On the simply connected target $N=\sph\times\sph\times\sph$
write $(u,v_1,v_2)$ for the three coordinates and $y=u_3$ for the
height of the first. With $g_i$ the unit round metrics, put
\[
 g_N=g_0+A(y)g_1+A(-y)g_2 .
\]
Choose $A$ smooth and nonincreasing, equal to $2$ on $[-1,-1/2]$
and to $2-y$ on $[1/2,1]$. For instance take
$A(y)=1+\int_y^1\eta(x)\dd x$, where $\eta$ increases smoothly
from zero to one on $[-1/2,1/2]$, is constant outside that interval
and satisfies $\eta(x)+\eta(-x)=1$.

\begin{proposition}\label{prop:open-class}
Fix $E_0>8\pi$ and the parameters of Theorem~\ref{main}. There is
$\delta>0$ such that
\[
 \mathcal U=\{f_0=(u,v_1,v_2):\ \deg v_1=\deg v_2=1,\quad
                   E(f_0)<\min\{E_0,8\pi+\delta\}\}
\]
is a nonempty open subset of $H^3(\sph,N)$ with the following
properties. For every $f_0\in\mathcal U$ the ordinary harmonic map
heat flow develops a finite-time singularity, whereas the solution of
\eqref{flow} is global and $E_\infty=8\pi$. Counting the base, every tree of
Theorem~\ref{thm:energy} has exactly two nonconstant components.
One has $u=p_+$ and degree one in $v_1$, the other has $u=p_-$
and degree one in $v_2$; in each case the remaining projection is
constant.

Let $\Pi$ be the path between these components. Even for the
prescribed times of Theorem~\ref{thm:energy},
\[
 \max_{e\in\Pi}\lim_{m\to\infty}\liminf_{j\to\infty}
 \operatorname{diam}_N f(t_j)(N_{e,j}^m)\ \ge\ \pi/2 .
\]
For a tree of Theorem~\ref{thm:geo} write $\ell_e\in[0,\infty]$
for the limiting length on edge $e$. Then
\[
 \#\Pi\le2,\qquad \sum_{e\in\Pi}\ell_e\ge\pi,\qquad
 \max_{e\in\Pi}\ell_e\ge\pi/2 ,
\]
where $\#\Pi$ counts edges. In the notation of
Proposition~\ref{prop:length},
\[
 \liminf_{j\to\infty}\max_{e\in\Pi}n_{e,j}\mathcal E_{e,j}
 \ \ge\ \pi^3/4 .
\]
\end{proposition}

\begin{proof}
Openness follows from continuity of energy and the embedding
$H^3\hookrightarrow C^0$, since uniformly close maps are homotopic.
The maps in the next subsection prove nonemptiness for every
$\delta>0$.

We first determine which harmonic spheres can occur in the limit.
Consider a finite collection of harmonic spheres in $N$ for which
the degrees of each of the last two projections sum to one. Write
$e_0,e_1,e_2$ for the round energy densities of the three projections.
Since $E_{\rm rd}(v_i)\ge4\pi|\deg v_i|$, the total energy satisfies
\begin{equation}\label{warped:excess}
 E_{\rm tot}-8\pi\ \ge\
 \sum\int\big[e_0+(A(y)-1)e_1+(A(-y)-1)e_2\big]\vol .
\end{equation}
This inequality does not require harmonicity. On $|y|\le3/4$ the
integrand is at least a fixed positive multiple of the full energy
density.

A nonconstant harmonic sphere $Q$ meeting $|y|\le1/2$ has a
uniformly positive amount of energy in $|y|<3/4$. Indeed $Q$ is
weakly conformal since its Hopf differential vanishes. There is an
immersed point with image $b$ in $|y|<5/8$: otherwise $dQ$ would
vanish throughout the preimage of this open band, each component of
the preimage would be both open and closed, and $Q$ would be constant. Fix
$0<R<\min\{\operatorname{inj}(N)/2,1/8\}$. Height is $1$-Lipschitz,
so $B_R(b)$ lies in $|y|<3/4$. Set $d=\dist_N(b,Q)$ and
$G(r)=E(Q;\{d<r\})$. The Hessian of half the squared distance
from $b$ is $g_N+O(d^2)$. Integrating $\Delta(d^2/2)$ and using
the coarea formula gives, for almost every $r$,
\[
 (2-Cr^2)G(r)\le r\int_{\{d=r\}}|\nabla d|
                 \le rG'(r),\qquad 0<r<R,
\]
where $|\nabla d|^2\le e(Q)$ by conformality. The immersed sheet
gives $\liminf_{r\downarrow0}G(r)/r^2\ge\pi$. Hence
$G(R)\ge\pi R^2e^{-CR^2/2}$, since the singular part of $dG$ is
nonnegative.

Choose $0<\delta<4\pi$ smaller than the resulting lower bound for
the excess in \eqref{warped:excess}. If $E_{\rm tot}<8\pi+\delta$,
each nonconstant component lies in one of the caps $y>1/2$ and
$y<-1/2$. In the first cap we have
$A(-y)=2$, so $v_2$ is a round harmonic sphere of energy less
than $\delta$ by \eqref{warped:excess}, hence constant. The equation
for the height is
\[
 \Delta y=-y|du|^2-\tfrac12(1-y^2)|dv_1|^2 .
\]
Integration forces $u=p_+$ on a nonconstant component, and $v_1$
is then a round harmonic sphere. In $y<-1/2$ the roles are reversed.
A nonconstant round harmonic sphere is holomorphic or antiholomorphic
and has energy $4\pi|\deg|$. The degree sums and $E_{\rm tot}<12\pi$
therefore force exactly one degree-one sphere in each cap. Their total
energy is $8\pi$. Even after adding all constant components the union
of the images is disconnected: its height projection is finite and
contains both $1$ and $-1$.

This classification applies to either flow whenever the energy
identity holds. Indeed, the two degrees are preserved as long as
the solution is regular, and each is the sum of the corresponding
degrees on the limiting components. To see the latter, integrate the
pullbacks of the two round area forms on compact component cores and
use strong $H^1$ convergence there. Since $A\ge1$, the integrals over
the complement are bounded in absolute value by the energy there,
which tends to zero as the cores exhaust the components.

If the ordinary flow existed smoothly for all positive time, the
energy law would give times tending to infinity with $L^2$ tension
tending to zero. The small-energy estimate \cite[Lemma~2.1]{WWZ}
gives strong local $H^1$ convergence off finitely many concentration
points, and the limit is harmonic by vanishing tension and removability.
About each point choose a coordinate disk whose closure lies in a
larger isothermal disk containing no other concentration point.
Thus convergence is strong even on closed outer annuli of the smaller
disk, and the flat $L^2$ tensions there and on the whole disk tend
to zero by conformal covariance. The energy identity and no-neck
theorem \cite[Theorem~1.1]{WWZ} on these disks give a connected
union of the images of the base and the bubbles. This contradicts
the classification above.

For the modified flow \eqref{flow}, Theorems~\ref{main} and~\ref{thm:energy} give
global existence and the energy identity. The classification now
yields the two asserted components and $E_\infty=8\pi$.
Every child subtree contains a nonconstant component. Consequently
an interior vertex of $\Pi$ can only be the lowest common ancestor
of the two components: any other interior vertex would be a ghost
with a further child subtree, giving a third nonconstant component.
Thus $\Pi$ has at most two edges. Let $d_e$ denote the distance
in $N$ between the two attaching values on $e$. The first projection
does not increase distances. Its values on the two nonconstant
components are antipodal, and at any intervening constant vertex
both marks have the same image. Hence $\sum_{\Pi}d_e\ge\pi$.

To pass from $d_e$ to the diameter of the neck, fix $m$ large.
The two boundary circles of $N_{e,j}^m$ then lie in compact regular
regions of the adjacent charts. By
\eqref{prescribed} their images converge to the images of the
corresponding circles on the components. As $m\to\infty$ the latter
shrink to the attaching values. Since taking the closure does not
change the diameter, the iterated lower limit of the diameters is
at least $d_e$. The limit in $m$ exists by nesting. Since $\Pi$ has
at most two edges and $\sum_{e\in\Pi}d_e\ge\pi$, at least one of
these lower limits is at least $\pi/2$. On a geodesic tree we also
have $\ell_e\ge d_e$, and \eqref{eq:length} gives the energy bound.
\end{proof}

\subsection{Equality for symmetric initial data}

On the round Riemann sphere write $s=-\log|z|$, $\theta=\arg z$
and $Q(z)=(2\Re z,2\Im z,1-|z|^2)/(1+|z|^2)$. Choose a smooth
odd nondecreasing $F$ equal to one on $[1,\infty)$. For $H>0$ put
$\delta_H=e^{-2H}$, $\psi_H(s)=(\pi/2)F(s/H)$ and
\[
 f_H(z)=\big((\cos\psi_H(s),0,\sin\psi_H(s)),
                       Q(z/\delta_H),Q(1/(\delta_H z))\big).
\]
The first projection is constant near each pole and has energy
$\pi\int_{\R}|\psi_H'|^2\dd s=O(H^{-1})$. The last two have degree
one since $z\mapsto1/z$ is holomorphic. The round energy of $v_1$
on $s<H$ is the area of $Q(\{|z|>e^H\})$, hence $O(e^{-2H})$,
and its weight on $s\ge H$ is one. The reflected estimate holds
for $v_2$. Thus $E(f_H)=8\pi+O(H^{-1})$ and $f_H\in\mathcal U$
for all sufficiently large $H$.

\begin{proposition}\label{prop:sharp}
For all sufficiently large $H$, every tree of Theorem~\ref{thm:energy}
for \eqref{flow} from $f_H$ has constant base $(p_0,p_-,p_-)$
and one degree-one bubble at each of $0$ and $\infty$, with
respective images
\[
 \{p_+\}\times\sph\times\{p_-\},\qquad
 \{p_-\}\times\{p_-\}\times\sph .
\]
In every geodesic tree of Theorem~\ref{thm:geo} the two connections,
oriented from the base towards the bubbles, are the minimizing arcs
\[
 \Gamma_\pm(r)=\big((\cos r,0,\pm\sin r),p_-,p_-\big),
             \qquad 0\le r\le\pi/2 ,
\]
respectively. On each edge $n_{e,j}\mathcal E_{e,j}\to\pi^3/4$.
\end{proposition}

\begin{proof}
By uniqueness and the intrinsic definitions of $w_f$ and $X_f$,
the solution inherits the symmetries of $f_H$.
Rotating $z$ through $\theta$ fixes $u$ and rotates $v_1,v_2$ through
$\theta,-\theta$ about the vertical axis. Inversion $z\mapsto1/z$
reflects $u$ across the equator and interchanges $v_1,v_2$. At $z=0$
the pair $(v_1,v_2)$ therefore takes values in $\{p_+,p_-\}^2$ and
remains $(p_+,p_-)$ by continuity; at infinity it remains $(p_-,p_+)$.

The first projection stays on the closed semicircle $u_2=0$, $u_1\ge0$.
Indeed, the first component of the tension is
\[
 \Delta_h u+|du|^2u-\tfrac12
   \big(A'(y)|dv_1|^2-A'(-y)|dv_2|^2\big)(p_+-yu).
\]
Thus $u_1,u_2$ solve the same homogeneous scalar equation with
principal and drift terms $w_f^{-1}\Delta_h+X_f$ and bounded
zeroth-order coefficient on each finite time interval. Uniqueness
and the maximum principle give the assertion. In particular $u=p_0$
on $s=0$ by inversion and rotation. The harmonic base inherits the
symmetries. By Proposition~\ref{prop:open-class} a nonconstant base
would have $u=p_+$ or $u=p_-$, contrary to the inversion symmetry.
The base is therefore constant with first projection $p_0$.
The limiting energy measure has a nonempty finite set of atoms,
invariant under rotations and inversion. This set must be
$\{0,\infty\}$, with one bubble at each pole.

To determine the other two coordinates of the base, write
$b_i(s,t)=(v_i)_3$. Since $|\partial_\theta v_i|^2=1-b_i^2$ and
$|\partial_s b_i|\le\sqrt{1-b_i^2}\,|\partial_s v_i|$, for every
interval $I$ at each time we have
\begin{equation}\label{warped:variation}
 2\pi\osc_I b_i
 \le\pi\int_I\big(|\partial_s v_i|^2+1-b_i^2\big)\dd s
 =E_{\rm rd}(v_i;I\times S^1).
\end{equation}
Put $\varepsilon=E(f_H)-8\pi$. By \eqref{warped:excess} applied to
$f(t)$ and Cauchy--Schwarz from $s=0$, we have
$|y|\le(\varepsilon/\pi)^{1/2}$ on $|s|\le1$, so each round
fiber energy there is at most $C\varepsilon$ for large $H$.
If $b_i(0,t)=0$, \eqref{warped:variation} would give
$|b_i|\le C\varepsilon$ on this strip, contradicting the bound
on its angular energy. Both heights start negative at $s=0$ and
remain so. Strong $H^1$ convergence on the strip and
\eqref{warped:variation} now give $b_i(0,t_j)\to-1$, since the
constant base values are fixed by rotations.

On $s\ge0$ the round energy of $v_1$ is at least $2\pi$ by
\eqref{warped:variation} and its value at $z=0$. Its bubble must
therefore be at $0$, since the base is constant and no energy is
lost. Likewise the $v_2$ bubble is at infinity. The round energy
of $v_2$ on $s\ge0$ tends to zero, as does that of $v_1$ on $s\le0$.
By \eqref{warped:variation} the inactive projections tend uniformly
to $p_-$ on the respective hemispheres. This proves the assertions
about the component images.

It remains to identify the connecting geodesics.
The bubble charts may be centered at the poles. Indeed, in the
coordinate $z$ at zero or $1/z$ at infinity, a center at distance
much larger than its scale $\sigma_j$ from the pole would, by rotation,
give arbitrarily many disjoint copies of a disk of radius $C\sigma_j$
carrying fixed positive energy. Thus recentering requires only bounded
translations after rescaling. In either coordinate $\zeta$, the energy
on $m\sigma_j\le|\zeta|\le1$ tends to zero as $j\to\infty$ and then
$m\to\infty$, since the single bubble exhausts the hemisphere energy.
By \eqref{warped:variation} both fibers tend uniformly to $p_-$ there
in the same limits. Bounded shifts of the rescaled centers do not
affect this conclusion on trimmed necks.

The oscillation on each neck circle tends uniformly to zero on the
trimmed intervals of Proposition~\ref{prop:length}. Hence the limiting
curves lie in the closed semicircle
\[
 \big\{((\cos r,0,\sin r),p_-,p_-): |r|\le\pi/2\big\}.
\]
The attaching values on each edge differ. A unit speed geodesic in
this semicircle has $|r'|=1$ with constant sign, excluding a reversal
or an infinite ray. The only possible connections are $\Gamma_\pm$.
They minimize length since the first projection does not increase
distances. By Proposition~\ref{prop:length} the whole trimmed cylinder
converges uniformly to the arc and the omitted ends approach its
endpoints in the limit described there. The concentric coordinate annuli
and $N_{e,j}^m$ are cofinal as the trimming increases, so the limiting
neck diameter on these sequences is also $\pi/2$. Substitution in
\eqref{eq:length} gives the stated energy limits.
\end{proof}

\bibliographystyle{amsplain}
\bibliography{green_geodesic_references}

@article{CDY,
  author  = {Chang, K.-C. and Ding, W.-Y. and Ye, R.},
  title   = {Finite-time blow-up of the heat flow of harmonic maps from surfaces},
  journal = {\href{https://doi.org/10.4310/jdg/1214448751}{J. Differential Geom.}},
  volume  = {36},
  year    = {1992},
  pages   = {507--515},
  doi     = {10.4310/jdg/1214448751}
}

@article{HRT,
  author  = {Huxol, T. and Rupflin, M. and Topping, P. M.},
  title   = {Refined asymptotics of the {Teichm\"uller} harmonic map flow into general targets},
  journal = {\href{https://doi.org/10.1007/s00526-016-1019-2}{Calc. Var. Partial Differential Equations}},
  volume  = {55},
  year    = {2016},
  pages   = {Art.~85},
  doi     = {10.1007/s00526-016-1019-2}
}

@article{MP,
  author  = {Minakshisundaram, S. and Pleijel, {\AA}.},
  title   = {Some properties of the eigenfunctions of the {Laplace}-operator on {Riemannian} manifolds},
  journal = {Canad. J. Math.},
  volume  = {1},
  year    = {1949},
  pages   = {242--256}
}

@article{Moser,
  author  = {Moser, J.},
  title   = {A {Harnack} inequality for parabolic differential equations},
  journal = {Comm. Pure Appl. Math.},
  volume  = {17},
  year    = {1964},
  pages   = {101--134}
}

@misc{Park,
  author        = {Park, W.},
  title         = {Smoothness of conformal heat flow of harmonic maps},
  howpublished  = {\href{https://arxiv.org/abs/2304.03444}{arXiv:2304.03444}},
  archiveprefix = {arXiv},
  eprint        = {2304.03444},
  year          = {2023}
}

@article{Parker,
  author  = {Parker, T. H.},
  title   = {Bubble tree convergence for harmonic maps},
  journal = {\href{https://doi.org/10.4310/JDG/1214459224}{J. Differential Geom.}},
  volume  = {44},
  year    = {1996},
  pages   = {595--633},
  doi     = {10.4310/JDG/1214459224}
}

@article{PW,
  author  = {Parker, T. H. and Wolfson, J. G.},
  title   = {Pseudo-holomorphic maps and bubble trees},
  journal = {J. Geom. Anal.},
  volume  = {3},
  year    = {1993},
  pages   = {63--98}
}

@article{Rup,
  author  = {Rupflin, M.},
  title   = {Convergence of almost harmonic maps to geodesic bubble trees},
  journal = {\href{https://doi.org/10.1007/s12220-026-02445-6}{J. Geom. Anal.}},
  volume  = {36},
  year    = {2026},
  pages   = {Art.~213},
  doi     = {10.1007/s12220-026-02445-6}
}

@article{RT,
  author        = {Rupflin, M. and Topping, P. M.},
  title         = {Flowing maps to minimal surfaces},
  journal       = {\href{https://arxiv.org/abs/1205.6298}{Amer. J. Math.}},
  volume        = {138},
  year          = {2016},
  pages         = {1095--1115},
  archiveprefix = {arXiv},
  eprint        = {1205.6298}
}

@article{SU,
  author  = {Sacks, J. and Uhlenbeck, K.},
  title   = {The existence of minimal immersions of 2-spheres},
  journal = {Ann. of Math.},
  volume  = {113},
  year    = {1981},
  pages   = {1--24}
}

@article{Struwe,
  author  = {Struwe, M.},
  title   = {On the evolution of harmonic mappings of {Riemannian} surfaces},
  journal = {Comment. Math. Helv.},
  volume  = {60},
  year    = {1985},
  pages   = {558--581}
}

@incollection{Topping,
  author    = {Topping, P. M.},
  title     = {An example of a nontrivial bubble tree in the harmonic map heat flow},
  booktitle = {\href{https://warwick.ac.uk/fac/sci/maths/people/staff/peter_topping/papers/bubtree2017.pdf}{Harmonic Morphisms, Harmonic Maps, and Related Topics}},
  series    = {Chapman \& Hall/CRC Research Notes in Mathematics},
  volume    = {413},
  publisher = {Chapman \& Hall/CRC},
  year      = {2000},
  pages     = {185--191},
  url       = {https://warwick.ac.uk/fac/sci/maths/people/staff/peter_topping/papers/bubtree2017.pdf}
}

@article{WWZ,
  author        = {Wang, W. and Wei, D. and Zhang, Z.},
  title         = {Energy identity for approximate harmonic maps from surfaces to general targets},
  journal       = {\href{https://arxiv.org/abs/1603.00990}{J. Funct. Anal.}},
  volume        = {272},
  year          = {2017},
  pages         = {776--803},
  archiveprefix = {arXiv},
  eprint        = {1603.00990}
}

@misc{base,
  author        = {Zhang, Z.},
  title         = {{Harmonic Map Heat Flow Coupled to a Green-Potential}},
  howpublished  = {\href{https://arxiv.org/abs/2609.25893}{arXiv:2609.25893}},
  archiveprefix = {arXiv},
  eprint        = {2609.25893},
  year          = {2026},
  month         = sep
}

@misc{radial,
  author        = {Zhang, Z.},
  title         = {Critical radial {Green} potential heat flow: a tension-controlled residue and a two-bubble example},
  howpublished  = {\href{https://arxiv.org/abs/2611.11290}{arXiv:2611.11290}},
  archiveprefix = {arXiv},
  eprint        = {2611.11290},
  year          = {2026},
  month         = nov
}
\end{document}